\documentclass[10pt, reqno]{amsart}
\usepackage{amsmath, amsthm, hyperref}
\usepackage{times}
\usepackage{amsfonts}
\usepackage{amssymb}
\usepackage{mathtools}
\mathtoolsset{showonlyrefs}
\usepackage{xcolor} 
\usepackage{graphicx} 
\usepackage{cite} 
\usepackage{booktabs}
\usepackage{enumitem}
\setenumerate{itemsep=5pt} 
\setitemize{itemsep=5pt, leftmargin=10pt} 
\setlist[enumerate]{leftmargin=*, itemsep=5pt} 
\usepackage{algorithm}
\usepackage{algpseudocode}
\algrenewcommand\algorithmicrequire{\textbf{Input:}}
\algrenewcommand\algorithmicensure{\textbf{Output:}}

\renewcommand{\L}{\mathbb{L}}
\newcommand{\M}{\mathsf{M}}

\newcommand{\Q}{\mathbb{Q}}

\newcommand{\cR}{\mathcal{R}}
\renewcommand{\S}{\mathcal{S}}
\newcommand{\V}{\mathcal{V}}
\newcommand{\Z}{\mathbb{Z}}

\newcommand{\K}{\mathbb{K}}
\renewcommand{\O}{\mathcal{O}}
\renewcommand{\P}{\mathcal{P}}

\newcommand{\0}{{\color{lightgray}0}}
\newcommand{\tr}{\operatorname{tr}}

\newcommand{\p}{\mathfrak{p}}
\newcommand{\q}{\mathfrak{q}}
\newcommand{\s}{\mathfrak{s}}
\newcommand{\mdim}{\operatorname{mdim}}
\newcommand{\semigroup}[1]{\langle #1\rangle}

\renewcommand{\pmod}[1]{\,\,(\operatorname{mod}#1)}

\newcommand{\megamatrix}[9]{\begin{bmatrix} #1 & #2 & #3 \\ #4 & #5 & #6\\ #7 & #8 & #9\end{bmatrix}}
\newcommand{\minimatrix}[4]{\begin{bmatrix} #1 & #2\\ #3 & #4 \end{bmatrix}}

\newcommand{\GL}{\operatorname{GL}}
\newcommand{\diag}{\operatorname{diag}}

\newtheorem{thm}{Theorem}[section]
\newtheorem{prop}[thm]{Proposition}
\newtheorem{cor}[thm]{Corollary}

\newtheorem{lemma}[thm]{Lemma}

\theoremstyle{definition}
\newtheorem{ex}[thm]{Example}

\newtheorem{prob}{Problem}

\newtheorem{remark}[thm]{Remark}

\allowdisplaybreaks
\begin{document}
\title[Power-integral matrices over number fields II]{Power-integral matrices over number fields II:  divisibility of fundamental Lucas sequences, the characterization of matricial-dimension two semigroups, and a negative answer to the field-independence problem}
\dedicatory{In memory of Florian Luca}

\author{Theo Chinn}
\address{Department of Mathematics and Statistics, Pomona College, 610 N. College Ave., Claremont, CA 91711, USA}
\email{twcz2023@mymail.pomona.edu}

\author[S.R.~Garcia]{Stephan Ramon Garcia}
\address{Department of Mathematics and Statistics, Pomona College, 610 N. College Ave., Claremont, CA 91711, USA}
\email{stephan.garcia@pomona.edu}
\urladdr{\url{https://stephangarcia.sites.pomona.edu/}}

\author{Deniz Tanaci}
\address{Department of Mathematics and Statistics, Pomona College, 610 N. College Ave., Claremont, CA 91711, USA}
\email{dtia2024@mymail.pomona.edu}

\author{Chengyi Zhu}
\address{Department of Mathematics, University of Wisconsin--Madison, 480 Lincoln Dr., Madison, WI 53706, USA}
\email{czhu284@wisc.edu}

\thanks{SRG was partially supported by NSF grant DMS-2452084.}



\begin{abstract}
We prove that an additive subsemigroup of the nonnegative integers containing zero has matricial dimension two over some number field if and only if it does over every number field. A new divisibility theorem for Lucas sequences yields a complete characterization of such semigroups and an efficient recognition algorithm. In particular, numerical semigroups of matricial dimension at most two are precisely the saturated numerical semigroups. For every number field other than the rationals, we exhibit a numerical semigroup of matricial dimension three over that field and four over the rationals; the dimension three is the least possible. Finally, we establish equality of the matricial dimensions over a number field and over the rationals whenever a minimal-size representing matrix over that field has at most one nonzero entry in each row or in each column.
\end{abstract}

\maketitle
\section{Introduction}
Throughout this paper, a \emph{semigroup} means an additive
subsemigroup of $\Z_{\geq0}$ containing $0$. For positive integers $n_1,n_2,\ldots,n_s$, we write
$\langle n_1,n_2,\ldots,n_s\rangle$ for the semigroup they generate. Every semigroup $S$ has a unique finite minimal generating
set, which is empty precisely when $S=\{0\}$, the \emph{zero semigroup}. A \emph{numerical semigroup} is a semigroup whose complement
in $\Z_{\geq0}$ is finite. Equivalently, a nonzero semigroup is numerical if the greatest common divisor of its nonzero
elements is one.  The \emph{multiplicity} of a nonzero semigroup $S$ is $m(S)=\min(S\setminus\{0\})$.

Let $\K$ be a number field with ring of integers $\O_{\K}$. If $R$ is a commutative ring and $d\geq1$ is an integer,
then $\M_d(R)$ denotes the ring of $d\times d$ matrices with entries in $R$.
For $A\in\M_d(\K)$, the \emph{exponent semigroup} of $A$ over $\K$ is
\begin{equation*}
    \S_{\K}(A)=\{n\in\Z_{\geq0}:A^n\in\M_d(\O_{\K})\},
\end{equation*}
in which $A^0=I$ is the $d\times d$ identity matrix.
We say that $A$ is \emph{power integral} over $\K$ if $\S_{\K}(A)\neq\{0\}$~\cite{PIMNF};
this concept was motivated by related work over the rational field $\Q$ \cite{PRM, christofides2025powers}.
The \emph{matricial dimension} of a semigroup $S$ over $\K$, denoted by $\mdim_{\K}S$, is the least integer
$d\geq1$ such that $S=\S_{\K}(A)$ for some $A\in\M_d(\K)$~\cite{PIMNF}.

Chhabra, Garcia, F.~Zhang, and H.~Zhang established the finiteness of $\mdim_{\Q}S$~\cite{NSRM1}.
For a numerical semigroup $S\neq\Z_{\geq0}$, they showed that $\mdim_{\Q}S\leq F(S)+1$, in which
$F(S)=\max(\Z_{\geq0}\setminus S)$ is the \emph{Frobenius number} of $S$.
Later, Chhabra, Garcia, and O'Neill proved that $\mdim_{\Q}S\leq m(S)$ whenever
$S$ is nonzero~\cite[Corollary~3.6]{NSRM2}.
Since $\O_{\K}\cap\Q=\Z$, every rational matrix has
the same exponent semigroup over $\K$ as over $\Q$.
Consequently, $\mdim_{\K}S$ is well defined and
$\mdim_{\K}S\leq\mdim_{\Q}S$.
Moreover, $\mdim_{\K}S=1$ if and only if $S=\{0\}$
or $S=\Z_{\geq0}$~\cite[Section~5, p.~245]{PIMNF}.

The study of exponent semigroups of rational matrices was continued by Chhabra and Garcia, who characterized
semigroups of matricial dimension two through the $p$-adic valuations of Lucas sequences~\cite{NSRM3},
and by Chinn, Feng, Garcia, and Jiang, who computed the matricial dimension of every numerical semigroup $S$
with $F(S) \leq 10$~\cite{NSRM4}. Volkov sharpened the multiplicity bound in terms of Ap\'ery sets and proved a variety of substantial results~\cite{Volkov}. Chinn, Feng, Garcia, and H.~Zhang extended this setting
from $\Q$ to arbitrary number fields and posed the following problems~\cite{PIMNF}.

\begin{prob}\label{Problem:DimensionTwo}
For a semigroup $S$, are the following equivalent: (a) $\mdim_{\Q} S = 2$; (b) $\mdim_{\K} S = 2$ for some number field $\K$; (c) $\mdim_{\K} S = 2$ for every number field $\K$?
\end{prob}

\begin{prob}\label{Problem:FieldIndependent}
Is $\mdim_{\K} S = \mdim_{\Q} S$ for every semigroup $S$ and every number field $\K$? 
\end{prob}

In this paper, we answer Problem~\ref{Problem:DimensionTwo} in the affirmative and Problem~\ref{Problem:FieldIndependent}
in the negative. First we need the results of Section~\ref{Section:LucasDivisibility},
which establishes a novel divisibility theorem for fundamental Lucas
sequences over $\O_{\K}$ (Theorem~\ref{Theorem:LucasDivisibility})
that requires no coprimality assumption on the parameters
and avoids the case-by-case analysis of $p$-adic valuations
in~\cite{NSRM3}.

In Section~\ref{Section:DimTwo}, we use the Lucas-sequence result to prove
Theorem~\ref{Theorem:DimensionTwo}, which characterizes semigroups of matricial dimension two arithmetically,
as finite intersections of elementary semigroups (those of the form $\langle a\rangle$ or $\langle a\rangle\cup\Z_{\geq b}$ with $a,b\geq2$),
and as positive integer multiples of saturated numerical semigroups.
In particular, a numerical semigroup $S\neq\Z_{\geq0}$ has matricial dimension two over a number field if and only if
$S$ is saturated. 

Our characterization of matricial-dimension two semigroups is constructive and
yields a recognition algorithm (Algorithm~\ref{alg:DimTwo}), presented in Section~\ref{Section:TwoAlgorithm}, that determines
whether a semigroup given by a finite generating set has matricial dimension two.

In Section~\ref{sec:Tp}, we answer Problem~\ref{Problem:FieldIndependent} by constructing a certain numerical semigroup $T_p$ for every rational prime $p$. Its matricial dimension over a number field $\K$ is three if $p$ ramifies in $\K$ and four otherwise (Theorem~\ref{Theorem:Tp}). In particular, for every number field $\K \neq \Q$, there is a numerical semigroup of matricial dimension three over $\K$ and four over $\Q$ (Corollary~\ref{Corollary:Tp}). The dimension three is the least possible, since every semigroup of matricial dimension at most two over $\K$ has the same matricial dimension over $\Q$ (Theorem~\ref{Theorem:DimensionTwo}).

Finally, Section~\ref{Section:Sparse} shows that every matrix $A \in \M_d(\K)$ with at most one nonzero entry in each column or in each row has the same exponent semigroup as a rational matrix $B \in \M_d(\Q)$ with the same zero entries, yielding field independence beyond dimension two when $d = \mdim_{\K} \S_{\K}(A)$ (Theorem~\ref{Theorem:Sparse}).

\medskip\noindent\textbf{Dedication.}
The second listed author, who wrote many papers with Florian Luca over the years (including the short note \cite{PRM} that initiated the line of research undertaken here), discussed the field-independence problem with him at The 22nd International Fibonacci Conference at Galatasaray University, \.{I}stanbul on July 6th, 2026, shortly before Florian's untimely death on July 28th.  His interest was piqued when the second author remarked that the problem had stumped one of our colleagues.  Sadly, another collaboration with Florian was not to be.  We hope that he would have found this paper of interest.

\medskip\noindent\textbf{Acknowledgments.}  The authors acknowledge fruitful conversations with ChatGPT.

\section{A divisibility property of Lucas sequences}\label{Section:LucasDivisibility}
This section concerns a divisibility property of Lucas sequences over number fields (Theorem~\ref{Theorem:LucasDivisibility}) that is vital to the proof of our characterization of semigroups of matricial dimension two. The theorem is of independent interest: it requires neither coprimality of the parameters nor nonzero terms, and its proof avoids the case-by-case analysis of $p$-adic valuations in \cite{NSRM3}. First we require a few definitions.

For a nonzero prime ideal $\p$ of $\O_{\K}$, let $\nu_{\p}$ denote the normalized valuation associated with $\p$.
That is, $\nu_{\p}(0)=+\infty$, and for $x\in\K\setminus\{0\}$ the integer $\nu_{\p}(x)$ is the exponent of $\p$ in the factorization of the fractional ideal $x\O_{\K}$ into prime ideals.
The localization of $\O_{\K}$ at $\p$ is the discrete valuation ring
\begin{equation*}
    (\O_{\K})_{\p}
    =\bigg\{\frac{a}{b}:a,b\in\O_{\K},\ b\notin\p\bigg\}
    =\{x\in\K:\nu_{\p}(x)\geq0\}.
\end{equation*}
Moreover, $\O_{\K} = \bigcap_{\p\neq(0)}(\O_{\K})_{\p}$,
in which the intersection runs over the nonzero prime ideals of $\O_{\K}$. 

If $r \geq 1$ and $x,x_1,x_2,\ldots,x_r\in\O_{\K}$, then observe that
\begin{equation}\label{eq:IdealCriterion}
    x\in\sum_{i=1}^r x_i\O_{\K}
    \iff
    \nu_{\p}(x)\geq\min_{1\leq i\leq r}\nu_{\p}(x_i)
    \quad\text{for every nonzero prime ideal }\p.
\end{equation}
This criterion also covers the zero ideal: if $x_1=x_2=\cdots=x_r=0$, then the inequality on the right holds precisely when $x=0$.

For $P,Q\in\O_{\K}$, the fundamental Lucas sequence $U_n = U_n(P,Q)$ is defined by 
\begin{equation}\label{eq:LucasRecurrence}
    U_0=0,\qquad U_1=1,\qquad\text{and}\qquad
    U_{n+2}=PU_{n+1} - QU_n
\end{equation}
for $n \geq 0$~\cite[(2.1)--(2.2)]{BallotBook}.  We allow arbitrary parameters $P,Q$, including $P=Q=0$. Let $\lambda,\mu$ denote the zeros of $x^2-Px+Q$ in a splitting field over $\K$.  Then
\begin{equation}\label{eq:LucasZeroFormula}
    U_n(P,Q)=\sum_{j=0}^{n-1}\lambda^{n-1-j}\mu^j
\end{equation}
for $n \geq 1$ (using the convention $0^0 = 1$ throughout). The formula \eqref{eq:LucasZeroFormula} holds even if $\lambda = \mu$ (see~\cite[(2.5)--(2.6)]{BallotBook} for nonzero integer parameters). Indeed, since $\lambda+\mu=P$ and $\lambda\mu=Q$, the sum on the right satisfies the Lucas recurrence and has values $1$ and $P$ at $n=1$ and $n=2$, respectively.

The main result of this section is the following theorem. To state its rational specialization without exceptions, we define the greatest common divisor of integers $a_1,a_2,\ldots,a_r$ to be the nonnegative generator of the ideal $\sum_{i=1}^r a_i\Z$, and for a nonempty subset $X\subseteq\Z$, the nonnegative generator of the ideal generated by $X$ in $\Z$. In particular, $\gcd(0,0,\ldots,0)=0$. We use $a\mid b$ to mean $b\in a\Z$, so that $0\mid b$ if and only if $b=0$.
For $\K=\Q$, it asserts that
\begin{equation}\label{eq:RationalLucasDivisibility}
    \gcd\bigl(U_{s_1}(P,Q),U_{s_2}(P,Q),\ldots,U_{s_r}(P,Q)\bigr)
    \mid U_n(P,Q)
\end{equation}
if $n\geq\max\{s_1,s_2,\ldots,s_r\}$ and
$\gcd(s_1,s_2,\ldots,s_r)\mid n$.  Thus, if some but not all of the selected terms are zero, their gcd is the gcd of the nonzero terms; if all of the selected terms are zero, \eqref{eq:RationalLucasDivisibility} asserts that $U_n(P,Q)=0$. In either case, all of the indices $s_1,s_2,\ldots,s_r$ are retained in the hypotheses.

\begin{thm}\label{Theorem:LucasDivisibility}
Let $\K$ be a number field, let $P,Q\in\O_{\K}$, and let $n,s_1,s_2,\ldots,s_r$ be positive integers with $r\geq1$. If
$n\geq\max\{s_1,s_2,\ldots,s_r\}$ and $\gcd(s_1,s_2,\ldots,s_r)\mid n$, then
\begin{equation*}
    U_n(P,Q)\in\sum_{i=1}^r U_{s_i}(P,Q)\O_{\K}.
\end{equation*}
\end{thm}

\begin{proof}
Let $\lambda,\mu$ denote the zeros of $x^2-Px+Q$, and let $\L=\K(\lambda,\mu)$.
Since $P,Q\in\O_{\K} \subseteq \O_{\L}$, we have $\lambda,\mu\in\O_{\L}$. If $n=1$, then each $s_i=1$ and the assertion holds. If $\lambda=\mu=0$, then $P=Q=0$ and hence $U_n(P,Q)=0$ for $n\geq2$, so the assertion holds.  Thus, we assume that at least one of $\lambda$ and $\mu$ is nonzero.

Fix a nonzero prime ideal $\p$ of $\O_{\K}$ and a prime ideal $\q$ of $\O_{\L}$ lying above $\p$. Let $\cR=(\O_{\L})_{\q}$. Interchanging $\lambda$ and $\mu$ if necessary, we may assume that $\lambda\neq 0$ and $\nu_{\q}(\lambda)\leq\nu_{\q}(\mu)$, so that $\theta=\mu/\lambda\in\cR$. For $k \geq 1$, define
\begin{equation*}
    G_k(\theta)=\sum_{j=0}^{k-1}\theta^j\in\cR.
\end{equation*}
Then \eqref{eq:LucasZeroFormula} ensures that
\begin{equation}\label{eq:LucasNormalization}
    U_k(P,Q)
    =\sum_{j=0}^{k-1}\lambda^{k-1-j}\mu^j
    =\lambda^{k-1}G_k(\theta).
\end{equation}

For positive integers $a,b$, the identity
\begin{equation*}
    G_{a+b}(\theta)=G_b(\theta)+\theta^bG_a(\theta)
\end{equation*}
yields
\begin{equation*}
    G_{a+b}(\theta)\cR+G_a(\theta)\cR
    =G_b(\theta)\cR+G_a(\theta)\cR.
\end{equation*}
Observe that the ideal above does not change under passage from the pair $(a+b,a)$ to $(b,a)$.  Thus, the Euclidean algorithm ensures that
\begin{equation*}
    G_a(\theta)\cR+G_b(\theta)\cR
    =G_{\gcd(a,b)}(\theta)\cR.
\end{equation*}
Repeated application of this identity gives
\begin{equation}\label{eq:LucasIdealGCD}
    \sum_{i=1}^r G_{s_i}(\theta)\cR=G_h(\theta)\cR,
\end{equation}
in which $h=\gcd(s_1,s_2,\ldots,s_r)$. These identities hold even when one or more of the geometric sums are zero.
Since $h\mid n$ by hypothesis, we have
\begin{equation*}
    G_n(\theta)
    =\sum_{j=0}^{n/h-1}\sum_{k=0}^{h-1}\theta^{jh+k}
    =\bigg(\sum_{k=0}^{h-1}\theta^k\bigg)
      \bigg(\sum_{j=0}^{n/h-1}(\theta^h)^j\bigg)
    =G_h(\theta)G_{n/h}(\theta^h).
\end{equation*}
Consequently, \eqref{eq:LucasIdealGCD} yields
\begin{equation*}
    G_n(\theta)\in G_h(\theta)\cR
    =\sum_{i=1}^r G_{s_i}(\theta)\cR.
\end{equation*}
Multiply this by $\lambda^{n-1}$, invoke \eqref{eq:LucasNormalization}, and obtain
\begin{equation*}
    U_n(P,Q)
    \in\sum_{i=1}^r \lambda^{n-1}G_{s_i}(\theta)\cR
    =\sum_{i=1}^r \lambda^{n-s_i}U_{s_i}(P,Q)\cR
    \subseteq\sum_{i=1}^r U_{s_i}(P,Q)\cR,
\end{equation*}
since $\lambda\in\cR$ and $n\geq s_i$. Consequently,
\begin{equation*}
    \nu_{\q}(U_n(P,Q))
    \geq\min_{1\leq i\leq r}\nu_{\q}(U_{s_i}(P,Q)).
\end{equation*}
Since the restriction of $\nu_{\q}$ to $\K$ is a positive integer multiple of $\nu_{\p}$, 
the inequality above holds with $\nu_{\p}$ in place of $\nu_{\q}$.
Since $\p$ was arbitrary, \eqref{eq:IdealCriterion} yields the desired result.
\end{proof}

For relatively prime nonzero integer parameters $P,Q$, the strong divisibility identity
\begin{equation*}
    \gcd(U_a,U_b)=|U_{\gcd(a,b)}|
\end{equation*}
yields \eqref{eq:RationalLucasDivisibility} \cite[Theorem~3, p.~23]{BallotBook}.
In contrast, Theorem~\ref{Theorem:LucasDivisibility} requires no coprimality assumption.
For example, $U_2(2,2)=U_3(2,2)=2$, but $U_1(2,2)=1$, so the strong divisibility identity fails.
Nevertheless, Theorem~\ref{Theorem:LucasDivisibility} ensures that $2\mid U_n(2,2)$ for every $n\geq3$.

For Lucas sequences over Dedekind domains, Li, Peruginelli, and
Sha established a strong divisibility theorem under coprimality
and nondegeneracy hypotheses~\cite[Theorem~1.5]{LiPeruginelliSha}.
In contrast, Theorem~\ref{Theorem:LucasDivisibility} requires
neither of these hypotheses.

\begin{ex}
Since $U_k(6,8)=2^{k-1}(2^k-1)$ for $k\geq1$, we have
$U_6(6,8) = 2^5 \cdot 3^2 \cdot 7$ and
$U_{10}(6,8)=2^9\cdot 3 \cdot 11 \cdot 31$,
so $\gcd(U_6(6,8),U_{10}(6,8))=96$.
Since $14>\max\{6,10\}$ and $\gcd(6,10)\mid14$, Theorem~\ref{Theorem:LucasDivisibility} ensures that $96\mid U_{14}(6,8)$, which can be verified from
$U_{14}(6,8)=2^{13}\cdot3\cdot43\cdot127$.
\end{ex}

\begin{ex}
Consider the sequence $U_k(2,2)$. We have $U_4=0$, $U_6=-8$, $U_8=0$, $U_{10}=32$, and $U_{12}=0$. Taking $s_1=4$, $s_2=6$, and $n=10$, we obtain $\gcd(U_4,U_6)=8\mid U_{10}$, since $\gcd(4,6)=2 \mid 10$. Although $U_4=0$ does not affect the gcd of the terms, its index cannot simply be discarded: $6\nmid10$. Taking instead $s_1=4$, $s_2=8$, and $n=12$, we obtain $\gcd(U_4,U_8)=0$ and $U_{12}=0$, since $\gcd(4,8)=4 \mid 12$.    
\end{ex}

\begin{remark}
For $\K=\Q$, Theorem~\ref{Theorem:LucasDivisibility}
can also be deduced from divisibility and valuation properties of Lucas sequences.

If $PQ=0$, then \eqref{eq:RationalLucasDivisibility}
follows from the elementary formulas
\begin{equation*}
    U_n(P,0)=P^{n-1},\qquad
    U_{2j}(0,Q)=0,\qquad
    U_{2j+1}(0,Q)=(-Q)^j
\end{equation*}
for $n\geq1$ and $j\geq0$.
If $Q=0$, then $s_i\leq n$ ensures that
$U_{s_i}\mid U_n$ for every $i$.
If $P=0$, then the assertion is immediate for even $n$.
For odd $n$, the hypothesis $\gcd(s_1,s_2,\ldots,s_r)\mid n$ ensures that some $s_i$
is odd, in which case $U_{s_i}\mid U_n$ since $s_i\leq n$.

Now suppose that $PQ\neq0$ and let $h=\gcd(s_1,s_2,\ldots,s_r)$. Let $p$ be a prime.
If $p\nmid\gcd(P,Q)$, then \cite[Theorem~6, p.~26]{BallotBook} ensures that
\begin{equation*}
    \min_{1\leq i\leq r}\nu_p(U_{s_i})=\nu_p(U_h).
\end{equation*}
Since $h\mid n$, we have $U_h\mid U_n$
\cite[Theorem~2, p.~22]{BallotBook}, so
\begin{equation*}
    \nu_p(U_n)\geq\min_{1\leq i\leq r}\nu_p(U_{s_i}).
\end{equation*}

For $p\mid\gcd(P,Q)$, the same inequality follows
from Ballot's explicit valuation formulas
\cite[Theorem~1.2]{Ballot2019} upon using both hypotheses
$n\geq\max\{s_1,s_2,\ldots,s_r\}$ and $h\mid n$.
Our proof avoids these case distinctions and applies
uniformly over every number field.
\end{remark}

\section{Matricial dimension \texorpdfstring{$2$}{2}}\label{Section:DimTwo}
In this section we provide a complete characterization of semigroups of matricial dimension two over a number field.  Theorem~\ref{Theorem:DimensionTwo} below answers Problem~\ref{Problem:DimensionTwo} and complements the Lucas-sequence characterization over $\Q$ in \cite{NSRM3} (while being more general and simpler).  In particular, Theorem~\ref{Theorem:DimensionTwo} shows that the condition $\mdim_{\K} S = 2$ is field independent.  Thus, a semigroup $S$ such that $\mdim_{\K} S < \mdim_{\Q} S$ must have $\mdim_{\K} S \geq 3$. 

\begin{thm}\label{Theorem:DimensionTwo}
Let $\{0\} \neq S\subsetneq\Z_{\geq 0}$ be a semigroup. The following are equivalent.
\begin{enumerate}
\item $\mdim_{\Q}S=2$.
\item $\mdim_{\K}S=2$ for every number field $\K$.
\item $\mdim_{\K}S=2$ for some number field $\K$.
\item If $n\geq1$, $S \cap (0,n) \neq \varnothing$, and $\gcd(S\cap(0,n))\mid n$, then $n \in S$.
\item $S$ is a finite nonempty intersection of semigroups of the form $\langle a\rangle$ or
    $\langle a\rangle\cup S_b$, in which $a,b\geq2$ and $S_b = \{0\} \cup \Z_{\geq b}$.
\item $S = g S'$ for some integer $g \geq 1$ and some saturated numerical semigroup $S'$.
\end{enumerate}
If any of these equivalent conditions hold, then $S = \S_{\Q}(A)$ for some upper-triangular $A \in \M_2(\Q)$ with distinct integer eigenvalues. 
\end{thm}

Regarding the terminology in (f),
a numerical semigroup $S$ is \emph{saturated} if whenever $s, s_1,s_2, \ldots, s_r \in S$ satisfy $s_j \leq s$ for all $1 \leq j \leq r$ and integers $z_1,z_2, \ldots, z_r$ satisfy $z_1 s_1 + z_2 s_2 + \cdots + z_r s_r \geq 0$, we have $s + z_1 s_1 + z_2 s_2 + \cdots + z_r s_r \in S$~\cite[Chapter~2, Section~3, p.~28]{Rosales}. In particular, $\Z_{\geq 0}$ is saturated.

For numerical semigroups, the equivalence of (e) and (f) was established by Rosales and Vasco
\cite[Lemma~2.3]{RosalesVasco}. We retain a constructive proof for arbitrary semigroups, since the construction is needed for the recognition algorithm in Section~\ref{Section:TwoAlgorithm}.

The proof of Theorem~\ref{Theorem:DimensionTwo} is long and deferred until Subsection~\ref{Subsection:DimTwoProof}.  We first consider a few examples and applications of the result.
The proof uses Theorem~\ref{Theorem:LucasDivisibility} from Section~\ref{Section:LucasDivisibility}.

\subsection{Examples and applications}\label{Subsection:TwoExamples}

For a numerical semigroup $S \neq \Z_{\geq 0}$, let $\s(S) = S \cap (0, F(S))$ denote its set of nonzero small elements.
The following corollary extends the small-element criterion \cite[Theorem~18]{NSRM3} to arbitrary number fields. Since the proof of Theorem~\ref{Theorem:DimensionTwo} bypasses the detailed, case-by-case analysis present in \cite{NSRM3}, its proof is fundamentally much simpler.  Indeed, the crucial Lucas-sequence theorem (Theorem~\ref{Theorem:LucasDivisibility}) handles all Lucas sequences at once.

\begin{cor}\label{cor:smallgcd}
If $S \neq \Z_{\geq 0}$ is a numerical semigroup with $\s(S) \neq \varnothing$ and $\gcd \s(S) = 1$, then $\mdim_{\K}S\geq3$ for every number field $\K$.
\end{cor}

\begin{proof}
Apply Theorem~\ref{Theorem:DimensionTwo}(d) with $n=F(S)$ and then observe that $S\cap(0,F(S))=\s(S)$ and $F(S)\notin S$.
\end{proof}

Recall that a \emph{gap} in a numerical semigroup $S$ is an element of $\Z_{\geq 0} \setminus S$.
Observe that condition~(d) need only be checked at gaps $n$ with $m(S)<n\leq F(S)$. Failure of this condition
at a single gap ensures that $\mdim_{\K}S\geq3$ for every number field $\K$, even if $\gcd\mathfrak{s}(S)>1$.

\begin{ex}
The numerical semigroup $S=\langle6,8\rangle\cup S_{14}$ has $F(S)=13$ and $\mathfrak{s}(S)=\{6,8,12\}$.
Since $\gcd\mathfrak{s}(S)=2$, Corollary~\ref{cor:smallgcd} does not apply. However, $10\notin S$ and $\gcd(S\cap(0,10))=\gcd(6,8)=2\mid10$, so Theorem~\ref{Theorem:DimensionTwo}(d) ensures that $\mdim_{\K}S\geq3$ for every number field $\K$.
\end{ex}

\begin{ex}
Consider the numerical semigroups
\begin{equation*}
    S=\langle5\rangle\cup S_{13}
    \qquad\text{and}\qquad
    T=\{0,8,10\}\cup S_{13}.
\end{equation*}
Both have Frobenius number $12$ and exactly two positive small elements:
\begin{equation*}
    S\cap(0,12)=\{5,10\}
    \qquad\text{and}\qquad
    T\cap(0,12)=\{8,10\}.
\end{equation*}
Theorem~\ref{Theorem:DimensionTwo}(e) ensures that $\mdim_{\K}S=2$ for every $\K$.
Since
\begin{equation*}
    \gcd(T\cap(0,12))=\gcd(8,10)=2\mid12
\end{equation*}
and $12\notin T$, Theorem~\ref{Theorem:DimensionTwo}(d)
ensures that $\mdim_{\K}T\geq3$ for every number field $\K$.
Moreover, applying Theorem~\ref{Theorem:DimensionTwo}(d) to $\S_{\K}(A)$ shows that if $A\in\M_2(\K)$ and both $A^8$ and $A^{10}$
belong to $\M_2(\O_{\K})$, then so does $A^{12}$,
even though $12\notin\langle8,10\rangle$.
\end{ex}

Theorem~\ref{Theorem:DimensionTwo}(f) connects matricial dimension two with several classical notions in numerical semigroup theory.

\begin{cor}\label{Corollary:Saturated}
Let $\K$ be a number field. A numerical semigroup $S$ satisfies $\mdim_{\K} S\leq2$ if and only if $S$ is saturated.
Consequently, the following hold.
\begin{enumerate}
    \item Every such semigroup has the Arf property:
    if $x,y,z\in S$ satisfy $x\geq y\geq z$, then $x+y-z\in S$.
    \item The family of such semigroups is a Frobenius variety: it contains $\Z_{\geq0}$, is closed under finite
    intersections, and is closed under passing from $S\neq\Z_{\geq0}$ to $S\cup\{F(S)\}$.
\end{enumerate}
\end{cor}

\begin{proof}
If $S=\Z_{\geq0}$, then $S$ is saturated and $\mdim_{\K} S=1$. Otherwise, $\mdim_{\K} S\geq2$ and
$\gcd(S\setminus\{0\})=1$, so the asserted equivalence follows from Theorem~\ref{Theorem:DimensionTwo}(f) with $g=1$.
Since every saturated numerical semigroup has the Arf property and the family of saturated numerical semigroups
is a Frobenius variety, (a) and (b) follow from \cite[Lemma~3.31, p.~28, and Proposition~7.8, p.~94]{Rosales}.
\end{proof}

\begin{ex}\label{ex:frobenius-chain}
Let $R_0=\langle4,6,11,13\rangle$, whose six gaps are $1,2,3,5,7$, and $9$. The intersection decomposition
$R_0=(\langle4\rangle\cup S_6)
        \cap(\langle2\rangle\cup S_{11})$
and Theorem~\ref{Theorem:DimensionTwo}(e) ensure that $\mdim_{\K}R_0=2$ for every number field $\K$.
Successively adjoining the Frobenius number, we define $R_j=R_{j-1}\cup\{F(R_{j-1})\}$ for $1\leq j\leq6$.
We describe the resulting chain of numerical semigroups below.
\begin{center}
\setlength{\tabcolsep}{4pt}
\begin{tabular}{l l c l l}
\toprule
$j$ & $R_j$ & $F(R_j)$ & Minimal generators & Intersection decomposition \\
\midrule
$0$ & $\{0,4,6,8,10,11,\ldots\}$ & $9$ & $4,6,11,13$
    & $(\langle4\rangle\cup S_6)\cap(\langle2\rangle\cup S_{11})$ \\
$1$ & $\{0,4,6,8,9,10,\ldots\}$ & $7$ & $4,6,9,11$
    & $(\langle4\rangle\cup S_6)\cap(\langle2\rangle\cup S_9)$ \\
$2$ & $\{0,4,6,7,8,\ldots\}$ & $5$ & $4,6,7,9$
    & $\langle4\rangle\cup S_6$ \\
$3$ & $\{0,4,5,6,\ldots\}$ & $3$ & $4,5,6,7$
    & $S_4$ \\
$4$ & $\{0,3,4,5,\ldots\}$ & $2$ & $3,4,5$
    & $S_3$ \\
$5$ & $\{0,2,3,4,\ldots\}$ & $1$ & $2,3$
    & $S_2$ \\
$6$ & $\{0,1,2,\ldots\}$ & --- & $1$
    & $\Z_{\geq0}$ \\
\bottomrule
\end{tabular}
\end{center}
Corollary~\ref{Corollary:Saturated} says that matricial dimension along this chain remains two until the final step, at which it drops to one.
\end{ex}

In the examples below, we occasionally refer to several basic lemmas that are contained in Subsection \ref{Subsection:ThreeLemmas} below.  A few forward references seem preferable to breaking the flow.

The Frobenius-number condition in Corollary~\ref{Corollary:Saturated} cannot be omitted: introducing an element to a numerical semigroup can increase its matricial dimension.  

\begin{ex}\label{ex:adding-four}
Let $S=\langle3,7,8\rangle=\langle3\rangle\cup S_6$, so $F(S)=5$ and $\mdim_{\K}S=2$ for every number field $\K$ by Theorem~\ref{Theorem:DimensionTwo}(e). Observe that
\begin{equation*}
    S\cup\{4\}=\langle3,4\rangle
    \qquad\text{and}\qquad
    S\cup\{5\}=\langle3\rangle\cup S_5.
\end{equation*}
Since $\langle3,4\rangle$ contains $3$ and $4$ but not $5$,
Lemma~\ref{lem:consecutive} ensures that $\mdim_{\K}\langle3,4\rangle\geq3$.
Its multiplicity is $3$, so equality follows from Lemma~\ref{eq:DegBound} and~\cite[Corollary~3.6]{NSRM2}.
In contrast, Theorem~\ref{Theorem:DimensionTwo}(e) ensures that $\mdim_{\K}(S\cup\{5\})=2$. Thus,
\begin{equation*}
    \mdim_{\K}(S\cup\{4\})=3
    \qquad\text{and}\qquad
    \mdim_{\K}(S\cup\{5\})=2.
\end{equation*}
Although adjoining the Frobenius number preserves matricial dimension at most two, adjoining an arbitrary
gap need not, even if the resulting set is a numerical semigroup.
\end{ex}

The matricial-dimension two hypothesis in Corollary~\ref{Corollary:Saturated} cannot be omitted either:
adding the Frobenius number $F(S)$ to a numerical semigroup $S$ can increase its matricial dimension.
Consider the following example.

\begin{ex}\label{ex:frobenius-increase}
Let $S = \{0, 24, 25, 27, 30\} \cup \Z_{\geq 33}$, which is a numerical semigroup with $F(S) = 32$. We claim that
$\mdim_{\K} S = 3$ and $\mdim_{\K}(S \cup \{32\}) \geq 4$
for every number field $\K$. Let $B = D^{-1}CD$, in which
\begin{equation*}
 C = \begin{bmatrix} 0 & 0 & 18 \\ 1 & 0 & 54 \\ 0 & 1 & 729 \end{bmatrix}
 \qquad\text{and}\qquad
 D = \begin{bmatrix} 1 & 0 & 0 \\ 0 & 3^{11} & 0 \\ 0 & 8 \cdot 3^{12} & 3^{22} \end{bmatrix}.
\end{equation*}
A computation of $B^n$ for $1\leq n\leq35$, together with Lemma~\ref{lem:consecutive}, confirms that $\S_{\Q}(B)=S$.
For every $\K$, Lemma~\ref{eq:DegBound} yields $\mdim_{\K} S \leq 3$.
Since $S$ contains $24$ and $25$ but not $26$, Lemma~\ref{lem:consecutive} ensures that $\mdim_{\K} S \geq 3$.

Suppose toward a contradiction that $\mdim_{\K}(S \cup \{32\}) \leq 3$. Then $S \cup \{32\} = \S_{\K}(A)$ for some $A \in \M_3(\K)$. Let $x^3 - tx^2 - ux - w$ be the characteristic polynomial of $A$. By Lemma~\ref{Lemma:CharPoly}, we have $t, u, w \in \O_{\K}$. Let $y_j$ denote the entry of $A^{24+j}$ in a fixed position. The Cayley--Hamilton theorem gives
\begin{equation*}
 y_{j+3} = ty_{j+2} + uy_{j+1} + wy_j
\end{equation*}
for $j \geq 0$.
Since $24,25,27,30,32\in\S_{\K}(A)$, we have $y_0,y_1,y_3,y_6,y_8\in\O_{\K}$.
In particular, $ty_0,ty_1\in\O_{\K}$ and
\begin{equation*}
    ty_2=y_3-uy_1-wy_0\in\O_{\K}.
\end{equation*}
The sequence $(ty_j)_{j\geq0}$ satisfies the same recurrence and has its first three terms in $\O_{\K}$, so $ty_j\in\O_{\K}$ for every $j\geq0$.  Therefore,
\begin{equation*}
 y_{j+3} \equiv uy_{j+1} + wy_j \pmod{\O_{\K}}
\end{equation*}
for all $j \geq 0$. Since $y_1, y_3, y_6 \in \O_{\K}$, this gives
\begin{alignat*}{2}
    y_4 &\equiv uy_2 \pmod{\O_{\K}},
    &\qquad y_5 &\equiv wy_2 \pmod{\O_{\K}}, \\
    y_6 &\equiv u^2y_2 \pmod{\O_{\K}},
    & y_7 &\equiv 2uwy_2 \pmod{\O_{\K}}, \\
    y_8 &\equiv w^2y_2 \pmod{\O_{\K}}.
\end{alignat*}
Since $y_6, y_8 \in \O_{\K}$, we have
\begin{equation*}
 (uwy_2)^2 = (u^2y_2)(w^2y_2) \in \O_{\K}.
\end{equation*}
Since $\O_{\K}$ is integrally closed in $\K$, we have $uwy_2\in\O_{\K}$ and hence $y_7\in\O_{\K}$.
The position was arbitrary, so $31 \in \S_{\K}(A) = S \cup \{32\}$, a contradiction.
Thus, the family of numerical semigroups of matricial dimension at most three is not a Frobenius variety over any $\K$.
\end{ex}

\begin{remark}\label{rem:adding-elements}
Successively adjoining gaps to a numerical semigroup (always obtaining a numerical semigroup) eventually
yields $\Z_{\geq0}$, which has matricial dimension $1$. Matricial dimension can increase along the way, even
if only Frobenius numbers are adjoined (Examples~\ref{ex:adding-four} and~\ref{ex:frobenius-increase}).
However, in the latter case, matricial dimension cannot increase once it is at most two
(Corollary~\ref{Corollary:Saturated}).
\end{remark}

\subsection{Three basic lemmas}\label{Subsection:ThreeLemmas}
We next record three lemmas that were used above and that will be used in what follows. 
The first result extends \cite[Theorem~3.1]{NSRM1} to number fields;
the second generalizes \cite[Theorem~5.1]{NSRM1} to number fields; the third is \cite[Section~5, p.~245]{PIMNF}. 

Recall that the \emph{characteristic polynomial} of $A \in \M_d(\K)$ is the monic, degree-$d$ polynomial
$p_A(x) = \det(xI - A)$, in which $I$ is the $d \times d$ identity matrix.  The coefficient of $x^{d-1}$ in $p_A(x)$
is $-\tr A$ and its constant term is $(-1)^d \det A$.

\begin{lemma}\label{Lemma:CharPoly}
If $A\in\M_d(\K)$ and $A^n\in\M_d(\O_{\K})$ for some $n\geq1$, then $p_A(x) \in \O_{\K}[x]$.
\end{lemma}

\begin{proof}
Since $A^n \in \M_d(\O_{\K})$, we have $p_{A^n}(x) \in \O_{\K}[x]$.
By the Cayley--Hamilton theorem, $p_{A^n}(A^n) = 0$. Hence $f(A) = 0$ for the monic polynomial $f(x) = p_{A^n}(x^n) \in \O_{\K}[x]$. The existence of such an $f$ ensures that $p_A(x) \in \O_{\K}[x]$~\cite[Theorem~3.1]{PIMNF}.
\end{proof}

\begin{lemma}\label{lem:consecutive}
Suppose $S=\S_{\K}(A)$, where $A\in\M_d(\K)$ is power integral. If $n,n+1,\ldots,n+d-1\in S$, then $n+k\in S$ for every $k\geq0$.
\end{lemma}

\begin{proof}
By Lemma~\ref{Lemma:CharPoly}, the characteristic polynomial
$x^d+\sum_{j=0}^{d-1}c_jx^j$ of $A$ belongs to $\O_{\K}[x]$.
The Cayley--Hamilton theorem yields
\begin{equation*}
    A^{n+k+d}=-\sum_{j=0}^{d-1}c_jA^{n+k+j}
\end{equation*}
for $k\geq0$. Since the first $d$ terms of the sequence
$(A^{n+k})_{k\geq0}$ belong to $\M_d(\O_{\K})$ by hypothesis,
induction ensures that all its terms belong to $\M_d(\O_{\K})$.
\end{proof}

Let $A \oplus 0$ denote the block diagonal matrix with blocks $A$ and a square matrix of zeros. Since $(A \oplus 0)^n = A^n \oplus 0$ for $n \geq 1$, we have $\S_{\K}(A \oplus 0) = \S_{\K}(A)$; for $\K = \Q$ this is~\cite[Theorem~2.3(a)]{NSRM1}. Thus, $\mdim_{\K} S \leq d$ if and only if $S = \S_{\K}(A)$ for some $A \in \M_d(\K)$ (compare~\cite[Section~1, p.~334]{NSRM4} over $\Q$). Together with Lemma~\ref{lem:consecutive}, this implies that if a semigroup $S$ contains $k, k+1, \ldots, k+r-1$ for positive integers $k$ and $r$ and $k + r \notin S$, then $\mdim_{\K} S > r$ (compare~\cite[Lemma~3.3]{NSRM4} over $\Q$).

Chinn, Feng, Garcia, and H.~Zhang~\cite[Section~5, p.~245]{PIMNF} observed the following bounds relating $\mdim_{\K} S$ and $\mdim_{\Q} S$; we include the short proof.

\begin{lemma}\label{eq:DegBound}
Let $\K$ be a number field and let $S \subseteq \Z_{\geq 0}$ be a semigroup. Then
\begin{equation}\label{mdim-ineq}
 \mdim_{\K} S \leq \mdim_{\Q} S \leq [\K : \Q]\, \mdim_{\K} S.
\end{equation}
\end{lemma}

\begin{proof}
The first inequality follows from $\O_{\K}\cap\Q=\Z$.
For the second, let $d=\mdim_{\K}S$ and choose $A\in\M_d(\K)$ such that $S=\S_{\K}(A)$.
With respect to a $\Z$-basis of $\O_{\K}^d$, the $\Q$-linear transformation $x\mapsto Ax$ on $\K^d$
is represented by a rational matrix $B$ of size $d[\K:\Q]$. For $n\geq0$, the matrix $B^n$ has integer
entries if and only if $A^n\O_{\K}^d\subseteq\O_{\K}^d$, or equivalently,
$A^n\in\M_d(\O_{\K})$. Thus, $\S_{\Q}(B)=\S_{\K}(A)=S$, and hence $\mdim_{\Q}S\leq d[\K:\Q]$.
\end{proof}

\subsection{Proof of Theorem~\ref{Theorem:DimensionTwo}}\label{Subsection:DimTwoProof}
We are now ready to prove Theorem~\ref{Theorem:DimensionTwo}.

\medskip\noindent
(a) $\Rightarrow$ (b) $\Rightarrow$ (c).
The scalar case of Lemma~\ref{Lemma:CharPoly} shows that only $\{0\}$ and $\Z_{\geq0}$ have matricial
dimension one. Thus, Lemma~\ref{eq:DegBound} yields
$2\leq\mdim_{\K}S\leq\mdim_{\Q}S$ for every number field $\K$, which establishes both implications.

\medskip\noindent 
(c) $\Rightarrow$ (d).
Suppose that $S=\S_{\K}(A)$, in which $A\in\M_2(\K)$.  Let $P=\tr A$ and $Q=\det A$.
Since $A$ has an integral positive power, $P,Q\in\O_{\K}$ by Lemma~\ref{Lemma:CharPoly}.
We follow the proof of \cite[Proposition~15]{NSRM3}. The Cayley--Hamilton theorem and induction yield
\begin{equation}\label{eq:LucasPowerIdentity}
    A^k=U_k(P,Q)A-QU_{k-1}(P,Q)I
\end{equation}
for $k \geq 1$. Since $P,Q\in\O_{\K}$, the Lucas recurrence \eqref{eq:LucasRecurrence} ensures that $U_k(P,Q)\in\O_{\K}$ for every $k\geq0$. Thus,
\begin{equation*}
    k\in S
    \quad\Longleftrightarrow\quad
    U_k(P,Q)A\in\M_2(\O_{\K})
\end{equation*}
for $k \geq 1$, and also for $k = 0$ because $0 \in S$ and $U_0(P,Q)A = 0$. If $S\cap(0,n)\neq\varnothing$ and
$\gcd(S\cap(0,n))\mid n$, then Theorem~\ref{Theorem:LucasDivisibility} yields
\begin{equation*}
    U_n(P,Q)\in
    \sum_{s\in S\cap(0,n)}U_s(P,Q)\O_{\K}.
\end{equation*}
Since $U_s(P,Q)A\in\M_2(\O_{\K})$ for every $s\in S\cap(0,n)$, we conclude that
$U_n(P,Q)A\in\M_2(\O_{\K})$, so $n\in S$.

\medskip\noindent
(d) $\Rightarrow$ (e).
We first construct a semigroup $T$ that contains $S$ without assuming that condition (d) holds. We need this flexibility for the
algorithm in Section~\ref{Section:TwoAlgorithm}.

Let $s_1=h_1=m(S)$. Given $s_i$ and $h_i$, terminate the construction if $S\subseteq\langle h_i\rangle$.
Otherwise, define
\begin{equation}\label{eq:GCDConstruction}
    s_{i+1}=\min(S\setminus\langle h_i\rangle)
    \qquad\text{and}\qquad
    h_{i+1}=\gcd(h_i,s_{i+1}).
\end{equation}
Since $h_i\nmid s_{i+1}$, each $h_{i+1}$ is a proper divisor of $h_i$. Thus, the construction terminates,
say, with $s_k$ and $h_k$.  Therefore,
\begin{equation*}
    S\subseteq\langle h_k\rangle
    \qquad\text{and}\qquad
    h_k\mid h_{k-1}\mid\cdots\mid h_1.
\end{equation*}
Since $h_1=s_1$ and $h_{i+1}=\gcd(h_i,s_{i+1})$,
induction yields
\begin{equation*}
    h_i=\gcd(s_1,s_2,\ldots,s_i)
\end{equation*}
for $1\leq i\leq k$. In particular,
$h_k=\gcd(S\setminus\{0\})$: indeed, $h_k$ divides
every element of $S$ and is the greatest common
divisor of the positive elements $s_1,s_2,\ldots,s_k$
of $S$.

By definition, $s_{i+1}$ is the least element of $S$
not divisible by $h_i$. Thus, every element of $S$
less than $s_{i+1}$ is divisible by $h_i$, and hence
by $h_{i+1}$. Since $h_{i+1}\mid s_{i+1}$ as well,
every element of $S$ at most $s_{i+1}$ is divisible
by $h_{i+1}$. Consequently, $s_{i+2}>s_{i+1}$
whenever $s_{i+2}$ is defined.
Since $s_1=m(S)$ and $s_2$, if defined, is an element
of $S$ not divisible by $s_1$, we have $s_2>s_1$.
We conclude that
\begin{equation*}
    s_1<s_2<\cdots<s_k.
\end{equation*}

Let
\begin{equation}\label{eq:CandidateIntersection}
    T=\langle h_k\rangle\cap
    \bigcap_{j=1}^{k-1}
        \bigl(\langle h_j\rangle\cup S_{s_{j+1}}\bigr),
\end{equation}
in which the empty intersection is interpreted as $\Z_{\geq0}$.
By the definition of $s_{j+1}$, we have $S\subseteq\langle h_j\rangle\cup S_{s_{j+1}}$
for $1\leq j<k$. Since $S\subseteq\langle h_k\rangle$, it follows that $S\subseteq T$.

Let $U$ be a semigroup that contains $S$ and satisfies (d), with $U$ in place of $S$. 
We claim that $T\subseteq U$. Consider three cases for $n\in\Z_{\geq0}$.

\medskip
\noindent
\textsc{Case 1 ($n=0$).}
Observe that $0\in T$ and $0\in U$.

\medskip
\noindent
\textsc{Case 2 ($0<n<s_1$).}
If $k=1$, then $T=\langle h_1\rangle$.
If $k\geq2$, then $T\subseteq\langle h_1\rangle\cup S_{s_2}$.
Since $n<s_1=h_1$ and, if defined, $s_2>s_1$,
we have $n\notin T$ in either case.

\medskip
\noindent
\textsc{Case 3 ($n\geq s_1$).}
If $h_k\nmid n$, then $n\notin T$.
Otherwise, let $i$ be the least index such that $h_i\mid n$. We claim that
\begin{equation}\label{eq:IntersectionMembership}
    n\in T\quad\iff\quad n\geq s_i.
\end{equation}
Suppose first that $n\in T$. If $i=1$, then
$n\geq s_1$ by hypothesis. If $i\geq2$, then
$h_{i-1}\nmid n$. Since
$n\in\langle h_{i-1}\rangle\cup S_{s_i}$,
we have $n\in S_{s_i}$, so $n\geq s_i$.

Conversely, suppose that $n\geq s_i$.
If $1\leq j<i$, then $s_{j+1}\leq s_i\leq n$,
so $n\in S_{s_{j+1}}$.
If $i\leq j\leq k$, then $h_j\mid h_i\mid n$,
so $n\in\langle h_j\rangle$.
Thus, $n$ belongs to every factor in
\eqref{eq:CandidateIntersection}, which establishes
\eqref{eq:IntersectionMembership}.

Now suppose that $n\in T$, so that $n\geq s_i$.
If $n=s_i$, then $n\in S\subseteq U$.
If $n>s_i$, then $s_1,s_2,\ldots,s_i\in U\cap(0,n)$, so
\begin{equation*}
    \gcd(U\cap(0,n))
    \mid\gcd(s_1,s_2,\ldots,s_i)=h_i\mid n.
\end{equation*}
Since $U$ satisfies (d), we have $n\in U$.

\smallskip
The three cases establish that $T\subseteq U$.
Moreover, Case 2 and the fact that
$m(S)\in S\subseteq T$ ensure that $m(T)=m(S)$.

Now suppose that $S$ satisfies (d).
Taking $U=S$, we obtain $T\subseteq S$.
Since $S\subseteq T$ by construction, we conclude
that $S=T$.
If $h_k=1$, omit the factor $\langle h_k\rangle$ in
\eqref{eq:CandidateIntersection}, since
$\langle1\rangle=\Z_{\geq0}$; at least one factor remains, because $h_1=m(S)\geq2$ forces $k\geq2$ when $h_k=1$. Since $h_j>h_{j+1}\geq1$ and $s_{j+1}>s_1\geq2$
for $1\leq j<k$, each remaining factor has the
required form. Thus, (d) implies (e).

\medskip\noindent 
(e) $\Rightarrow$ (a).
We extend the constructions of Chinn, Feng, Garcia, and Jiang~\cite[Theorem~2.8(a), (c)]{NSRM4} from individual factors to finite intersections. Write $S=\bigcap_{i=1}^k T_i$, in which each $T_i$ is of the form $\langle a_i\rangle$ or $\langle a_i\rangle\cup S_{b_i}$, and let
\begin{equation*}
    e_i=
    \begin{cases}
        1& \text{if $T_i=\langle a_i\rangle$},\\
        b_i& \text{if $T_i=\langle a_i\rangle\cup S_{b_i}$}.
    \end{cases}
\end{equation*}
Dirichlet's theorem provides distinct odd primes $p_1,p_2,\ldots,p_k$ such that $p_i\equiv1\pmod{a_i}$.
For each $i$, let $g_i$ be a primitive root modulo every positive power of $p_i$.
Since $a_i\mid (p_i-1)$, the integer
\begin{equation*}
    z_i=g_i^{p_i^{e_i-1}(p_i-1)/a_i}
\end{equation*}
has multiplicative order $a_i$ modulo $p_i^j$
for every $1\leq j\leq e_i$.
Indeed, since $g_i$ has multiplicative order
$p_i^{j-1}(p_i-1)$ modulo $p_i^j$, we have
\begin{equation*}
    z_i^n\equiv1\pmod{p_i^j}
    \quad\iff\quad
    p_i^{j-1}(p_i-1)\mid
    \frac{np_i^{e_i-1}(p_i-1)}{a_i}
    \quad\iff\quad a_i\mid n.
\end{equation*}
Here we have used $j\leq e_i$ and $\gcd(p_i,a_i)=1$.

The Chinese remainder theorem provides an integer $z>1$ such that
$z\equiv z_i\pmod{p_i^{e_i}}$ for $1\leq i\leq k$.
Thus, if $1\leq j\leq e_i$, then
\begin{equation}\label{eq:OrderCongruence}
    p_i^j\mid ( z^n-1 ) \quad\iff\quad a_i\mid n.
\end{equation}
Let
\begin{equation*}
    q=\prod_{\{i:e_i>1\}}p_i
    \qquad\text{and}\qquad
    m=\prod_{i=1}^k p_i^{e_i},
\end{equation*}
in which an empty product is interpreted as one. Consider the rational matrix
\begin{equation*}
    B=\minimatrix{qz}{\frac{q(z-1)}{m}}{\0}{q}.
\end{equation*}
For $n \geq 0$, a computation yields
\begin{equation*}
    B^n=\minimatrix
        {q^nz^n}{\frac{q^n(z^n-1)}{m}}{\0}{q^n}.
\end{equation*}
Since the primes $p_1,p_2,\ldots,p_k$ are distinct,
\begin{equation*}
    B^n\in\M_2(\Z)
    \quad\iff\quad
    \text{$p_i^{e_i}\mid q^n(z^n-1)$ for every
    $1\leq i\leq k$}.
\end{equation*}
Fix $i$ and consider two cases.

\medskip\noindent
\textsc{Case 1}: Suppose that $T_i=\langle a_i\rangle$. Since $e_i=1$ and $p_i\nmid q$, \eqref{eq:OrderCongruence} yields
\begin{equation*}
    p_i^{e_i}\mid q^n(z^n-1)
    \quad\iff\quad p_i\mid z^n-1
    \quad\iff\quad a_i\mid n
    \quad\iff\quad n\in T_i.
\end{equation*}

\medskip\noindent
\textsc{Case 2}: Suppose that $T_i=\langle a_i\rangle\cup S_{b_i}$.
Since $e_i=b_i$ and $q$ is a product of distinct primes that includes $p_i$, we have $\nu_{p_i}(q)=1$.
If $n\geq b_i$, then $p_i^{b_i}\mid q^n$.
If $n<b_i$, then \eqref{eq:OrderCongruence} yields
\begin{equation*}
    p_i^{b_i}\mid q^n(z^n-1)
    \quad\iff\quad p_i^{b_i-n}\mid (z^n-1)
    \quad\iff\quad a_i\mid n.
\end{equation*}
Consequently,
\begin{equation*}
    p_i^{e_i}\mid q^n(z^n-1)
    \quad\iff\quad \text{$a_i\mid n$ or $n\geq b_i$}
    \quad\iff\quad n\in T_i.
\end{equation*}

\smallskip
In either case, $p_i^{e_i}\mid q^n(z^n-1)$ if and only if $n\in T_i$. Therefore,
\begin{equation*}
    \S_{\Q}(B)=\bigcap_{i=1}^k T_i=S,
\end{equation*}
so $\mdim_{\Q} S=2$ (since $\mdim_{\Q} S \geq 2$, as noted above).
Moreover, $B$ is upper triangular and its eigenvalues $qz$ and $q$ are distinct positive integers.

\medskip\noindent
(d) $\Rightarrow$ (f).
For a numerical semigroup $S'$ and $a \in S' \setminus \{0\}$, let 
\begin{equation*}
 d_{S'}(a) = \gcd\{x \in S' : 0 < x \leq a\}.   
\end{equation*}
By \cite[Theorem~4]{Saturated2004} (see also \cite[Proposition~3.34, p.~29]{Rosales}),
\begin{equation}\label{eq:SaturatedCriterion}
\text{$S'$ is saturated} \iff \text{$a + d_{S'}(a) \in S'$ for every $a \in S' \setminus \{0\}$}.
\end{equation}
Suppose that $S$ satisfies condition (d). Let $g=\gcd(S\setminus\{0\})\geq1$ and
$S'=\{g^{-1}s:s\in S\}$. Then $\gcd(S'\setminus\{0\})=1$, so $S'$ is a
numerical semigroup and $S=gS'$.

Let $a \in S' \setminus \{0\}$ and set $n = g(a + d_{S'}(a)) > ga$. Since $S \cap (0, n)$ contains $g x$ for every $x \in S'$ with $0 < x \leq a$, and since $d_{S'}(a)$ divides $a$, we have
\begin{equation*}
\gcd(S \cap (0, n)) \mid g d_{S'}(a) \mid g(a + d_{S'}(a)) = n.
\end{equation*}
Condition~(d) gives $n \in S$, so $a + d_{S'}(a) \in S'$. Thus, $S'$ is saturated by \eqref{eq:SaturatedCriterion}, so (f) holds.

\medskip\noindent
(f) $\Rightarrow$ (d).
Suppose that $S = g S'$, in which $g \geq 1$ is an integer and $S'$ is a saturated numerical semigroup. Let $n \geq 1$ be an integer such that $S \cap (0, n) \neq \varnothing$ and $\gcd(S \cap (0, n)) \mid n$. Since $g$ divides every element of $S$, it divides $n$, so $n = g m$ for some integer $m \geq 1$. Then $S \cap (0, n) = g(S' \cap (0, m))$, so $S' \cap (0, m)$ is nonempty.

Let $a$ be the maximum of $S' \cap (0, m)$. Since $S' \cap (0, m) = \{x \in S' : 0 < x \leq a\}$, 
\begin{equation*}
g d_{S'}(a) = \gcd(S \cap (0, n)) \mid n = g m.
\end{equation*}
Thus, $d_{S'}(a)$ divides both $m$ and $a$, and hence divides $m - a \geq 1$. Therefore,
\begin{equation*}
a < a + d_{S'}(a) \leq m.
\end{equation*}
Since $S'$ is saturated, \eqref{eq:SaturatedCriterion} yields $a + d_{S'}(a) \in S'$, so the maximality of $a$ implies that $a + d_{S'}(a) = m$. Thus, $m \in S'$ and $n = g m \in S$.

\medskip
This completes the proof of Theorem~\ref{Theorem:DimensionTwo}. \qed

\section{Recognizing semigroups of matricial dimension two}\label{Section:TwoAlgorithm}
For a semigroup $S$ other than $\{0\}$ or $\Z_{\geq0}$,
the construction in the proof of Theorem~\ref{Theorem:DimensionTwo}
produces the smallest semigroup $T$ of matricial dimension two that contains $S$. As we show below, the minimal
generating set of $T$ can be read directly from this construction. Since $S$ has matricial dimension two if
and only if $S=T$, this provides an efficient recognition algorithm that applies over every number field.

Recall that a generating set of a semigroup $S$ is \emph{minimal} if it does not contain $0$ and none of its
elements belongs to the semigroup generated by the remaining ones. Every semigroup $S$ has a unique finite minimal
generating set, which is $\varnothing$ for $S=\{0\}$.

\begin{prop}\label{prop:DimensionTwoGenerators}
Let $S\subseteq\Z_{\geq0}$ be a semigroup other than $\{0\}$ or $\Z_{\geq0}$, and let $s_i,h_i,T$ be as in \eqref{eq:GCDConstruction} and \eqref{eq:CandidateIntersection}. Let $m=m(S)$, let $\mathcal{G}_1=\{m\}$, and let
\begin{equation}\label{eq:GeneratorConditions}
    \mathcal{G}_i=\{n\in\Z:s_i\leq n<s_i+m,\ h_i\mid n,\ h_{i-1}\nmid n\}
\end{equation}
for $2\leq i\leq k$. 
Then the following hold.
\begin{enumerate}
    \item $T$ is the smallest semigroup of matricial dimension two containing $S$.
    \item The minimal generating set of $T$ is the disjoint union
    \begin{equation}\label{eq:MinimalGenerators}
        \bigcup_{i=1}^k\mathcal{G}_i,
    \end{equation}
    in which
    \begin{equation}\label{eq:GeneratorCount}
        |\mathcal{G}_i|=\frac{m}{h_i}-\frac{m}{h_{i-1}}
        \quad \text{for $2\leq i\leq k$}.
    \end{equation}
    \item If $\K$ is a number field, then $\mdim_{\K}S=2$ if and only if $\mathcal{G}_i\subseteq S$ for every $1\leq i\leq k$.
\end{enumerate}
\end{prop}

\begin{proof}
(a) By construction, $S\subseteq T$ and $m(T)=m(S)\geq 2$. As noted at the end of the proof that (d) implies (e) in Theorem~\ref{Theorem:DimensionTwo}, omitting the factor $\langle h_k\rangle$ when $h_k = 1$ expresses $T$ in the form required by condition~(e), so $\mdim_{\K}T=2$ for every number field $\K$. If $U$ is a semigroup containing $S$ with matricial dimension two, then $U$ satisfies condition~(d) of Theorem~\ref{Theorem:DimensionTwo}, and the proof of (d) $\Rightarrow$ (e) shows that $T\subseteq U$.

\medskip\noindent
(b) Since $m\in S\subseteq T$, we have $\mathcal{G}_1\subseteq T$. If $n\in\mathcal{G}_i$ for some $i\geq2$, then $i$ is the least index such that $h_i\mid n$, since $h_{i-1}\nmid n$ and the $h_j$ form a divisibility chain. Since $n\geq s_i$, it follows that \eqref{eq:IntersectionMembership} yields $n\in T$. Thus, $\mathcal{G}_i\subseteq T$ for every $1\leq i\leq k$.

Conversely, let $n$ be a positive element of $T$, and let $i$ be the least index such that $h_i\mid n$. If $i=1$, then $n$ is a positive multiple of $m$. If $i\geq2$, then $h_{i-1}\nmid n$ and, by \eqref{eq:IntersectionMembership}, $n\geq s_i$. Division of $n-s_i$ by $m$ yields integers $q\geq0$ and $t$ such that
\begin{equation*}
    n=qm+t\qquad\text{and}\qquad s_i\leq t<s_i+m.
\end{equation*}
As $h_i$ and $h_{i-1}$ divide $m$, we have $h_i\mid t$ and $h_{i-1}\nmid t$; thus, $t\in\mathcal{G}_i$, and \eqref{eq:MinimalGenerators} generates $T$.

It remains to establish minimality. Since $m(T)=m$, the element $m$ is a minimal generator of $T$. Suppose that $n\in\mathcal{G}_i$ for some $i\geq2$ and that $n=x+y$, in which $x,y$ are positive elements of $T$. Since $x,y\geq m$ and $n<s_i+m$, we have $x,y<s_i$. Since $T\subseteq\langle h_{i-1}\rangle\cup S_{s_i}$, both $x$ and $y$ are divisible by $h_{i-1}$. Consequently, $h_{i-1}\mid n$, which contradicts the definition of $\mathcal{G}_i$. This establishes minimality.

Since $h_i\mid h_{i-1}\mid m$, the interval $[s_i,s_i+m)$ contains precisely $m/h_i$ multiples of $h_i$ and $m/h_{i-1}$ multiples of $h_{i-1}$. Subtracting the latter count from the former yields \eqref{eq:GeneratorCount}. Moreover, the sets $\mathcal{G}_i$ are pairwise disjoint: if $i<j$, then every element of $\mathcal{G}_i$ is divisible by $h_i$, and hence by $h_{j-1}$, whereas no element of $\mathcal{G}_j$ is divisible by $h_{j-1}$.

\medskip\noindent
(c) By (a), $S$ has matricial dimension two if and only if $S=T$. By (b), since $S\subseteq T$, this is equivalent to $\mathcal{G}_i\subseteq S$ for every $1\leq i\leq k$.
\end{proof}

The \emph{embedding dimension} $e(S)$ of $S$ is the cardinality of its minimal generating set, and a numerical semigroup $S$ has \emph{maximal embedding dimension} if $e(S) = m(S)$.

\begin{cor}\label{cor:MaximalEmbeddingDimension}
If $S$ has matricial dimension two over some (and hence every) number field, then
\begin{equation}\label{eq:EmbeddingDimension}
    e(S)=\frac{m(S)}{\gcd(S\setminus\{0\})}.
\end{equation}
In particular, every numerical semigroup of matricial dimension two has maximal embedding dimension.
\end{cor}

\begin{proof}
With the notation of Proposition~\ref{prop:DimensionTwoGenerators}, we have $S=T$, and the sets in \eqref{eq:MinimalGenerators} are pairwise disjoint. Thus
\begin{equation*}
    e(S)=1+\sum_{i=2}^k\left(\frac{m}{h_i}-\frac{m}{h_{i-1}}\right)
    =\frac{m}{h_k}
    =\frac{m(S)}{\gcd(S\setminus\{0\})},
\end{equation*}
since $h_1=m$ and $h_k=\gcd(S\setminus\{0\})$. If $S$ is numerical, then the denominator is one.
\end{proof}

\begin{remark}\label{rem:saturated-closure}
When $S\neq\Z_{\geq0}$ is a numerical semigroup,  Theorem~\ref{Theorem:DimensionTwo}(f) shows that the
semigroup $T$ in Proposition~\ref{prop:DimensionTwoGenerators}(a) is the \emph{saturated closure} $\operatorname{Sat}(S)$ of $S$, that is, the smallest saturated numerical semigroup containing $S$ \cite[Proposition~3.39, p.~30]{Rosales}.
The integers $s_1,s_2,\ldots,s_k$ in \eqref{eq:GCDConstruction} constitute the minimal SAT-system of generators of $T$ in the terminology of \cite[Section~2]{RosalesBrancoTorrao} (that is, generators with respect to saturated closure rather than addition). The elements of $\operatorname{Sat}(S)$ can be listed directly from an ordered generating set of $S$; see \cite[Proposition~3.40, p.~31]{Rosales} and \cite[Lemma~5]{RosalesBrancoTorrao}.
Moreover, Corollary~\ref{cor:MaximalEmbeddingDimension} agrees with the fact that every saturated numerical semigroup has maximal embedding dimension \cite[Proposition~3.12 and Lemma~3.31, pp.~22 and~28]{Rosales}.

The GAP package \texttt{NumericalSgps} provides routines for recognizing saturated numerical semigroups and computing
saturated closures~\cite[Section~2.8]{NumericalSgps}. Proposition~\ref{prop:DimensionTwoGenerators}(b) provides
the minimal additive generating set of $T$ explicitly (including for semigroups that are not numerical).
Consequently, the algorithm below decides whether $\mdim_{\K} S=2$ by counting generators without listing the elements of $T$.
\end{remark}

Let $S=\langle a_1,a_2,\ldots,a_r\rangle$ be a semigroup other than $\{0\}$ or $\Z_{\geq 0}$ (with positive integers $a_1,a_2,\ldots,a_r$). The successive values $s_i$ in \eqref{eq:GCDConstruction} can be obtained directly from the given generators, since
\begin{equation}\label{eq:LeastGenerator}
    \min(S\setminus\langle h_i\rangle)=\min\{a_j:h_i\nmid a_j\}
\end{equation}
whenever either set is nonempty. Indeed, every element of $S$ not divisible by $h_i$ must be a sum involving at least one generator not divisible by $h_i$. That generator is no larger than the element itself. Conversely, each generator not divisible by $h_i$ belongs to $S\setminus\langle h_i\rangle$. In particular, the two sets are simultaneously empty or nonempty.

Algorithm~\ref{alg:DimTwo} determines whether a finitely generated semigroup $S$ has matricial dimension two over every number field $\K$.
\begin{algorithm}
\caption{Decision procedure for $\mdim_{\K} S = 2$}\label{alg:DimTwo}
\begin{algorithmic}[1]
\Require A finite list of nonnegative generators of $S$ (not necessarily minimal).
\Ensure \textbf{Yes} if $\mdim_{\K} S = 2$ for every number field $\K$, and \textbf{No} otherwise.
\State Discard $0$ and any repeated entries from the list.
\If{the remaining list is empty or contains $1$}
    \State \Return \textbf{No} \Comment{$\mdim_{\K} S = 1$}
\EndIf
\State Let $a_1, a_2, \ldots, a_r$ be the remaining generators.
\State $m \gets \min\{a_1, a_2, \ldots, a_r\}$ and $h \gets m$
\While{there exists $a_j$ with $h \nmid a_j$}
    \State $s \gets \min\{a_j : h \nmid a_j\}$
    \State $h' \gets \gcd(h, s)$ and $c \gets m/h' - m/h$
    \State Count the generators $a_j$ satisfying $s \leq a_j < s + m$, $h' \mid a_j$, and $h \nmid a_j$. \label{alg:count}
    \If{the count differs from $c$}
        \State \Return \textbf{No}
    \EndIf
    \State $h \gets h'$
\EndWhile
\State \Return \textbf{Yes}
\end{algorithmic}
\end{algorithm}

For each $2 \leq i \leq k$, as long as the preceding rounds pass, \eqref{eq:LeastGenerator} shows that in the round starting with $h = h_{i-1}$, the algorithm selects $s = s_i$ and $h' = h_i$ as in \eqref{eq:GCDConstruction}, and its required count $c$ equals $|\mathcal{G}_i|$ in \eqref{eq:GeneratorCount}. An element of $\mathcal{G}_i$ occurs among the given generators if and only if it belongs to $S$: indeed, since $S\subseteq T$ and the elements of $\mathcal{G}_i$ are minimal generators of $T$, no element of $\mathcal{G}_i$ can be written as a sum of two or more positive elements of $S$. Since repeated generators were discarded and every counted generator lies in $\mathcal{G}_i$, the count in line~\ref{alg:count} of Algorithm~\ref{alg:DimTwo} is at most $|\mathcal{G}_i|=c$; thus, a round passes precisely when $\mathcal{G}_i \subseteq S$. Since $\mathcal{G}_1 = \{m\} \subseteq S$, Proposition~\ref{prop:DimensionTwoGenerators}(c) proves correctness without testing semigroup membership, listing gaps, or computing the Frobenius number.

A failed count can also be used to obtain an explicit integer at which condition~(d) of Theorem~\ref{Theorem:DimensionTwo} fails.
Indeed, choose an element $t\in\mathcal{G}_i$ missing from the given generating set. By Proposition~\ref{prop:DimensionTwoGenerators}(b),
$t$ is a minimal generator of $T$, so $t\notin S$. Since $s_i\in\mathcal{G}_i$ occurs among the given generators,
we have $t>s_i$. Consequently,
$s_1,s_2,\ldots,s_i\in S\cap(0,t)$ and
\begin{equation*}
    \gcd(S\cap(0,t))\mid h_i\mid t,
\end{equation*}
so condition~(d) fails at $t$.
Each round that finds a generator $s$ computes a proper divisor $h'\leq h/2$ of the current gcd. Consequently, the number of such rounds, including a possible unsuccessful round, is at most
\begin{equation}\label{eq:RoundBound}
    \left\lfloor\log_2\frac{m(S)}{g}\right\rfloor
    \leq\lfloor\log_2 m(S)\rfloor,
    \qquad g=\gcd(a_1,a_2,\ldots,a_r).
\end{equation}
Indeed, every gcd encountered, including the one computed in an unsuccessful round, is a multiple of $g$. In addition to these rounds, at most one final search is needed to confirm that all generators are divisible by the current $h$. If desired, compute $g$ initially and return Yes as soon as $h=g$ (after any required count has passed), obviating this final search. One round requires only examination of the given generators, a gcd computation, two exact divisions, and a count based on elementary comparisons and divisibility tests. The bound \eqref{eq:RoundBound} concerns the number of rounds, not the number of individual integer operations.

\begin{cor}\label{cor:PreliminaryRejection}
Let $S=\langle a_1,a_2,\ldots,a_r\rangle$ be a semigroup other than $\{0\}$ or $\Z_{\geq0}$, in which
$a_1,a_2,\ldots,a_r$ are distinct positive integers. If
\begin{equation*}
    r<\frac{m(S)}{\gcd(a_1,a_2,\ldots,a_r)},
\end{equation*}
then $\mdim_{\K}S\geq3$ for every number field $\K$. In particular, if $S$ is numerical and $r<m(S)$,
then $\mdim_{\K}S\geq3$ for every number field $\K$.
\end{cor}

\begin{proof}
Since $a_1,a_2,\ldots,a_r$ generate $S$, we have
\begin{equation*}
    e(S)\leq r \quad\text{and}\quad \gcd(S\setminus\{0\})=\gcd(a_1,a_2,\ldots,a_r).
\end{equation*}
The result follows from Corollary~\ref{cor:MaximalEmbeddingDimension}.
\end{proof}

Corollary~\ref{cor:PreliminaryRejection} provides an immediate preliminary rejection test for the algorithm.
If the given generating set is minimal, equality
\begin{equation*}
    r=\frac{m(S)}{\gcd(a_1,a_2,\ldots,a_r)}
\end{equation*}
is necessary, but not sufficient, for $S$ to have matricial dimension two, as the following examples show.

\begin{ex}\label{Example:PairClose}
Consider
\begin{equation*}
    S=\langle 6,14,16,19,21,23\rangle
    \qquad\text{and}\qquad
    W=\langle 6,14,16,19,23,27\rangle,
\end{equation*}
whose generating sets differ only in replacing $21$ by $27$. Both generating sets are minimal: since $6$ is the only positive element at most $10$ in either semigroup, neither $14$ nor $16$ is decomposable; moreover, $3 \cdot 19 = 57 > 27$, so a decomposition of an odd generator into positive generators would use a smaller odd generator together with a positive even element, which is impossible because the positive differences among the odd generators in either list lie in $\{2,4,8\}$, none of which belongs to either semigroup. Both semigroups are numerical (as $\gcd(6,19)=1$) and have multiplicity and embedding dimension six.

In the first round of Algorithm~\ref{alg:DimTwo}, both semigroups have $m=h=6$, $s=14$, and $h'=\gcd(6,14)=2$, with required count $6/2-6/6=2$. Both generating sets contain the qualifying integers $14$ and $16$ in $[14,20)$, so both pass. In the second round, $h=2$, $s=19$, and $h'=\gcd(2,19)=1$, with required count $6/1-6/2=3$. The qualifying integers in $[19,25)$ are $19,21,23$: all three occur in the generating set of $S$, whereas only $19$ and $23$ occur in that of $W$. Thus $\mdim_{\K} S=2$ and $\mdim_{\K} W\geq3$ for every number field $\K$. For $S$, the parameters $(s_1,s_2,s_3)=(6,14,19)$ and $(h_1,h_2,h_3)=(6,2,1)$ yield $\mathcal{G}_2=\{14,16\}$, $\mathcal{G}_3=\{19,21,23\}$, and the decomposition
\begin{equation*}
    S=(\langle6\rangle\cup S_{14})
      \cap(\langle2\rangle\cup S_{19}).
\end{equation*}
For $W$, the missing element $21 \notin W$ witnesses the failure of condition~(d) of Theorem~\ref{Theorem:DimensionTwo}, since $6,14,16,19 \in W \cap (0,21)$ have greatest common divisor $1$. In particular, maximal embedding dimension does not imply matricial dimension two.
\end{ex}

\begin{ex}\label{Example:SmallPair}
A smaller pair with maximal embedding dimension is $S=\langle3,7,8\rangle$ and $W=\langle3,7,11\rangle$. In the first round, both have $m=h=3$, $s=7$, and $h'=1$, with required count $3/1-3/3=2$ and qualifying integers $7$ and $8$ in $[7,10)$.
Both occur in $S$, whereas $8$ is missing from $W$; hence $\mdim_{\K}S=2$ (with $S=\langle3\rangle\cup S_7$)
and $\mdim_{\K}W\geq3$ for every $\K$. Since $m(W)=3$, Lemma~\ref{eq:DegBound}
and~\cite[Corollary~3.6]{NSRM2} yield $\mdim_{\K}W=3$.
\end{ex}

\begin{ex}\label{ex:nonnumerical}
Let $S=\langle12,18,26,28,32,34\rangle$, which has $m=12$ and $g=2$, so $S$ is not numerical. Algorithm~\ref{alg:DimTwo} executes two rounds, in which the qualifying generators are those satisfying line~\ref{alg:count}:

\begin{center}
\begin{tabular}{cccccl}
\toprule
Round & $h$ & $s$ & $h'$ & Required count & Qualifying generators \\
\midrule
1 & $12$ & $18$ & $6$ & $12/6-12/12=1$ & $18$ \\
2 & $6$ & $26$ & $2$ & $12/2-12/6=4$ & $26,28,32,34$ \\
\bottomrule
\end{tabular}
\end{center}

Both rounds pass, and since every generator is even, the algorithm terminates with $h=2$; thus $\mdim_{\K} S=2$ for every number field $\K$, and \eqref{eq:EmbeddingDimension} gives $e(S)=12/2=6$ (with $\mathcal{G}_2=\{18\}$ and $\mathcal{G}_3=\{26,28,32,34\}$). From $(s_1,s_2,s_3)=(12,18,26)$ and $(h_1,h_2,h_3)=(12,6,2)$, equation~\eqref{eq:CandidateIntersection} yields
\begin{equation*}
    S=\langle2\rangle
      \cap(\langle12\rangle\cup S_{18})
      \cap(\langle6\rangle\cup S_{26})
     =\{0,12,18,24\}\cup\{26,28,30,32,\ldots\},
\end{equation*}
where the cyclic factor $\langle2\rangle$ excludes the odd integers at least $26$.
\end{ex}

\section{Field independence fails for every number field \texorpdfstring{$\K\neq \Q$}{K other than Q}}\label{sec:Tp}
In this section we answer Problem~\ref{Problem:FieldIndependent} in the negative: for each number field $\K\neq\Q$ we exhibit a numerical semigroup of matricial dimension three over $\K$ and four over $\Q$. The choice of semigroup depends only on a rational prime $p$ that ramifies in $\K$ (that is, $\nu_{\p}(p)\geq2$ for some nonzero prime ideal $\p$ of $\O_{\K}$). Recall that a rational prime ramifies in $\K$ if and only if it divides the discriminant of $\K$~\cite[Theorems~24 and~34, pp.~50 and~79]{marcus2018number}.

Fix a rational prime $p$ and let $r=p+2$ and $m=6r$.
Let $T_p$ consist of $0$, all integers at least $2m$,
and the following integers in $[m,2m)$:
\begin{equation}\label{eq:Tp-def}
\begin{aligned}
    T_p\cap[m,2m)
    &=\{n\in[m,2m):n\equiv0\pmod{3}\}
     \,\cup\,\{m+1,m+3p+1\}\\
    &\qquad \,\cup\,\{n\in[3m/2,2m):n\equiv1\pmod{3}\}.
\end{aligned}
\end{equation}
The sum of any two positive elements of $T_p$ is at least
$2m$, so $T_p$ is a numerical semigroup.
Since $m\in T_p$ and $2m-1\notin T_p$, we have
$m(T_p)=m$ and $F(T_p)=2m-1$.
For example, if $p=2$, then $m=24$ and
\begin{equation}\label{eq:T2}
    T_2=\{0,24,25,27,30,31,33,36,37,39,40,42,43,45,46\}
    \cup\Z_{\geq48}.
\end{equation}
Since $m,m+1\in T_p$ but $m+2\notin T_p$, Lemma~\ref{lem:consecutive} yields
$\mdim_{\K} T_p\geq3$ for every number field $\K$. 

The main result of this section is the following theorem.

\begin{thm}\label{Theorem:Tp}
For every number field $\K$ and every rational prime $p$, 
\begin{equation*}
 \mdim_{\K} T_p=
 \begin{cases}
  3&\text{if $p$ ramifies in $\K$},\\
  4&\text{otherwise}.
 \end{cases}
\end{equation*}
\end{thm}

\begin{cor}\label{Corollary:Tp}
If $\K$ and $\L$ are number fields and some rational prime ramifies in $\K$ but not in $\L$, then there is a numerical semigroup $S$ such that $\mdim_{\K} S=3$ and $\mdim_{\L} S=4$.  In particular, for every number field $\K\neq\Q$, there is a numerical semigroup $S$ such that $\mdim_{\K} S=3$ and $\mdim_{\Q} S=4$.
\end{cor}

\begin{proof}
The first statement follows immediately from Theorem \ref{Theorem:Tp}.  For the second, the discriminant of a number field
$\K \neq \Q$ is an integer at least $2$ in magnitude by Minkowski's bound~\cite[Corollary~3, p.~96]{marcus2018number}.
If $p$ is a prime divisor of the discriminant, then $p$ ramifies in $\K$ but not in $\Q$.  Now apply the first statement.
\end{proof}

By Theorem~\ref{Theorem:DimensionTwo}, three is the least value of $\mdim_{\K} S$ for
which $\mdim_{\K} S<\mdim_{\Q} S$ is possible. Thus, the dimensions in Corollary~\ref{Corollary:Tp} are best possible. Since the corollary applies to every quadratic field, the degree $[\K:\Q]=2$ is the least possible as well. For quadratic fields, Theorem~\ref{Theorem:Tp} takes the following form.

\begin{cor}\label{deg2-Tp-cor}
Let $D \ne 1$ be a squarefree integer and let $\K = \Q(\sqrt{D})$. For every rational prime $p$, we have $\mdim_{\Q} T_p = 4$. Moreover, the following hold.
\begin{enumerate}
    \item If $D \equiv 2$ or $3 \pmod{4}$, then $\mdim_{\K} T_2 = 3$.
    \item If $D \equiv 1 \pmod{4}$, then $\mdim_{\K} T_2 = 4$.
    \item If $p$ is an odd prime, then $\mdim_{\K} T_p = 3$ if $p\mid D$ and $\mdim_{\K} T_p = 4$ otherwise.
\end{enumerate}
\end{cor}

\begin{proof}
Since no prime ramifies in $\Q$, Theorem~\ref{Theorem:Tp} ensures that $\mdim_{\Q} T_p=4$. Since $D \ne 1$ is squarefree, the discriminant of $\K$ is
\begin{equation*}
 \begin{cases}
  4D&\text{if $D\equiv2$ or $3\pmod4$},\\
  D&\text{if $D\equiv1\pmod4$}.
 \end{cases}
\end{equation*}
Therefore, $2$ ramifies in $\K$ if and only if $D \equiv 2$ or $3 \pmod{4}$. An odd prime $p$ ramifies in $\K$ if and only if $p\mid D$. Thus, the result follows from Theorem~\ref{Theorem:Tp}.
\end{proof}

\begin{ex}
The previous corollary implies that $T_2$ has matricial dimension four over $\Q(\sqrt{5})$, whereas $T_5$ has matricial dimension three over this field. Moreover, if $p$ ramifies in $\K$, then it ramifies in every number field that contains $\K$, so $T_p$ has matricial dimension three over each such field. Since $2$ ramifies in $\Q(i)$, the matricial dimension of $T_2$ decreases from four over $\Q(\sqrt{5})$ to three over $\Q(\sqrt{5},i)$.    
\end{ex}

The key to the proof of Theorem~\ref{Theorem:Tp} is that
\begin{equation}\label{eq:Tp-pair}
    m+3p+1\in T_p
    \qquad\text{and}\qquad
    m+3p+4\notin T_p.
\end{equation}

In Subsection~\ref{subsec:Tp-necessary}, we use the recurrence for the entries of powers of a $3\times3$
matrix to show that the pattern in \eqref{eq:Tp-def}, particularly \eqref{eq:Tp-pair}, forces $p$ to ramify
in $\K$ if $\mdim_{\K}T_p=3$. After establishing two auxiliary lemmas in
Subsection~\ref{subsec:Tp-local}, we use the binomial theorem in Subsection~\ref{subsec:Tp-three} to construct
a $3\times3$ representing matrix for $T_p$ over $\K$ when $p$ ramifies in $\K$.
Finally, Subsection~\ref{subsec:Tp-four} provides a $4\times4$ rational representing matrix for $T_p$,
thereby completing the proof of Theorem~\ref{Theorem:Tp}.

\subsection{Necessity of ramification for matricial dimension three}\label{subsec:Tp-necessary}
Recall that $\mdim_{\K}T_p\geq3$ for every number field $\K$. The next proposition shows
that equality is possible only if $p$ ramifies in $\K$. Its proof shares some ideas with the argument in
Example~\ref{ex:frobenius-increase}.

\begin{prop}\label{prop:Tp-necessary}
If $\mdim_{\K} T_p=3$, then $p$ ramifies in $\K$.
\end{prop}

\begin{proof}
Suppose that $T_p=\S_{\K}(A)$ for some $A\in\M_3(\K)$.
Since $m+3p+4\notin T_p$, some entry of $A^{m+3p+4}$
has a negative valuation at some nonzero prime ideal
$\p$ of $\O_{\K}$.
We fix $\p$ and the position of this entry.
We claim that $\nu_{\p}(p)\geq2$; that is, $p$ ramifies
in $\K$.

Let $\V=(\O_{\K})_{\p}$ and let $y_j$ denote the entry
of $A^{m+j}$ in this fixed position.
Since $m$ is a multiple of $3$, the definition of $T_p$
ensures that
\begin{equation*}
    \text{$y_{3k}\in\V$ for $k\geq0$}
    \qquad\text{and}\qquad
    \text{$y_j\in\V$ for $j\geq m$}.
\end{equation*}
Moreover, by \eqref{eq:Tp-def} and \eqref{eq:Tp-pair},
\begin{equation*}
    y_1,y_{3p+1}\in\V
    \qquad\text{and}\qquad
    y_{3p+4}\notin\V.
\end{equation*}

Write $p_A(x)=x^3-tx^2-ux-w$, in which $t,u,w\in\O_{\K}$ by Lemma~\ref{Lemma:CharPoly}.
Then the Cayley--Hamilton theorem yields
\begin{equation}\label{eq:Tp-CH}
    y_{j+3}=ty_{j+2}+uy_{j+1}+wy_j
\end{equation}
for $j\geq0$. Taking $j=0$, we obtain $ty_2=y_3-uy_1-wy_0\in\V$.
The sequence $(ty_j)_{j\geq0}$ satisfies
\eqref{eq:Tp-CH} and its first three terms belong
to $\V$, so induction yields $ty_j\in\V$ for all
$j\geq0$. Consequently,
\begin{equation}\label{eq:ThreeStepRecurrence}
    y_{j+3}\equiv uy_{j+1}+wy_j\pmod{\V}
\end{equation}
for all $j\geq0$, in which congruence is with respect to the $\V$-module $\K/\V$.

We claim that
\begin{equation}\label{eq:Tp-second}
\begin{aligned}
    y_{3k+2}&\equiv w^ky_2\pmod{\V} && \text{for $k\geq0$},\\
    y_{3k+1}&\equiv kuw^{k-1}y_2\pmod{\V} && \text{for $k\geq1$}.
\end{aligned}
\end{equation}
The first congruence holds trivially for $k=0$. Taking $j=3k+2$ in \eqref{eq:ThreeStepRecurrence} and using $y_{3k+3}\in\V$, we obtain
\begin{equation*}
    y_{3k+5}\equiv uy_{3k+3}+wy_{3k+2}
    \equiv wy_{3k+2}\pmod{\V}
\end{equation*}
for $k\geq0$, which establishes the first congruence in \eqref{eq:Tp-second} by induction.

To establish the second congruence, take $j=3k+1$
in \eqref{eq:ThreeStepRecurrence} and invoke the
first congruence in \eqref{eq:Tp-second} to obtain
\begin{equation}\label{eq:Tp-first}
    y_{3k+4}\equiv uy_{3k+2}+wy_{3k+1}
    \equiv uw^ky_2+wy_{3k+1}\pmod{\V}
\end{equation}
for $k\geq0$. Taking $k=0$ and using $y_1\in\V$, we obtain $y_4\equiv uy_2\pmod{\V}$, which establishes
the second congruence for $k=1$. If the second congruence holds for some $k\geq1$, then \eqref{eq:Tp-first} yields
\begin{equation*}
    y_{3k+4}\equiv uw^ky_2+w(kuw^{k-1}y_2)
    =(k+1)uw^ky_2\pmod{\V}.
\end{equation*}
This completes the induction.

Since $y_{3p+1}\in\V$ and $y_{3p+4}\notin\V$, taking $k=p$ and $k=p+1$ in the second congruence of \eqref{eq:Tp-second} yields
\begin{equation}\label{eq:Tp-valuation}
    puw^{p-1}y_2\in\V
    \qquad\text{and}\qquad
    uw^py_2\notin\V
\end{equation}
because $p+1\in\V$. In particular, $u,w,y_2$ are all nonzero, and
\begin{equation*}
    \nu_{\p}(uw^py_2)<0
    \leq\nu_{\p}(puw^{p-1}y_2).
\end{equation*}
Thus, $\nu_{\p}(w)<\nu_{\p}(p)$.

On the other hand, $uw^p\in\V$, so
\eqref{eq:Tp-valuation} implies that $y_2\notin\V$.
Since $y_j\in\V$ for every $j\geq m$, the first
congruence of \eqref{eq:Tp-second} ensures that
$w^ky_2\in\V$ for all sufficiently large $k$.
Hence $\nu_{\p}(w)>0$, and we conclude that
\begin{equation*}
    0<\nu_{\p}(w)<\nu_{\p}(p).
\end{equation*}
Since these valuations are integers, we have $\nu_{\p}(p)\geq2$.  Thus, $p$ ramifies in $\K$.
\end{proof}

\subsection{Two lemmas for the constructions}\label{subsec:Tp-local}

The constructions in Subsections~\ref{subsec:Tp-three} and~\ref{subsec:Tp-four} require two lemmas. The first allows us to impose different integrality conditions at different prime ideals and to combine the resulting matrices into a single matrix. The second reduces the integrality of a matrix power to a condition on a single entry of a similar matrix.

\begin{lemma}\label{lem:Tp-crt}
Let $S\neq\Z_{\geq0}$ be a numerical semigroup with multiplicity $m$
and let $d\geq2$. Suppose that there are a finite set $\P$ of
nonzero prime ideals of $\O_{\K}$ and matrices $B_{\q}\in\M_d(\K)$
for $\q\in\P$ such that, for every $n\geq m$,
\begin{equation*}
n\in S
\iff B_{\q}^n\in\M_d((\O_{\K})_{\q})
\text{ for all }\q\in\P.
\end{equation*}
Then $\mdim_{\K} S\leq d$.
\end{lemma}

\begin{proof}
We first exclude the exponents $1,2,\ldots,m-1$. Choose a nonzero prime ideal $\q_0\notin\P$ and an
element $\rho\in\q_0\setminus\q_0^2$. Let
\begin{equation*}
    B_{\q_0}=\minimatrix{\rho}{\rho^{1-m}}{\0}{\0}\oplus0,
\end{equation*}
in which the zero matrix has size $d-2$ and is omitted if $d=2$. Since
\begin{equation*}
    \minimatrix{\rho}{\rho^{1-m}}{\0}{\0}^n
    =\minimatrix{\rho^n}{\rho^{n-m}}{\0}{\0}
\end{equation*}
for $n\geq1$, we have
$B_{\q_0}^n\in\M_d((\O_{\K})_{\q_0})$ if and only if $n=0$ or $n\geq m$. Thus, upon adjoining $\q_0$ to $\P$,
we may assume that the equivalence in the statement of the lemma holds for every $n\geq0$.

Let $c=F(S)+1$ be the conductor of $S$ and define $\ell=c+d-1$. Choose a positive integer $b$ such that
$bB_{\q}\in\M_d(\O_{\K})$ and $\q\mid b\O_{\K}$ for every $\q\in\P$.
For each prime ideal $\q$ dividing $b\O_{\K}$ but not belonging to $\P$, let $B_{\q}=0$.
The Chinese remainder theorem, applied entrywise, provides a matrix $C\in\M_d(\O_{\K})$ such that
\begin{equation*}
    C\equiv bB_{\q}\pmod{\q^{\ell \nu_{\q}(b)}}
\end{equation*}
for every prime ideal $\q$ dividing $b\O_{\K}$. Let $A=b^{-1}C$. Raising the preceding congruence
to the $n$th power and dividing by $b^n$ yields
\begin{equation*}
    A^n-B_{\q}^n\in\M_d((\O_{\K})_{\q})
\end{equation*}
for $0\leq n\leq \ell$, since $\ell\nu_{\q}(b)\geq n\nu_{\q}(b)$.

At every nonzero prime ideal $\q$ not dividing $b\O_{\K}$, we have $A\in\M_d((\O_{\K})_{\q})$.
Consequently, $\S_{\K}(A)$ and $S$ agree on $[0,\ell]$. In particular, $\S_{\K}(A)$ contains the
$d$ consecutive integers $c,c+1,\ldots,c+d-1$, so Lemma~\ref{lem:consecutive} ensures that it
contains every integer at least $c$. Therefore, $\S_{\K}(A)=S$ and $\mdim_{\K}S\leq d$.
\end{proof}

\begin{lemma}\label{lem:Tp-entry}
Let $\V$ be the localization of $\O_{\K}$ at a nonzero prime ideal, let $\gamma\in \V$ be nonzero, and let $d\geq3$.
Suppose that $C\in\M_d(\V)$ satisfies $C^m\in \gamma\M_d(\V)$ for some integer $m\geq1$, and let
\begin{equation*}
 E=\diag(1,\gamma,\ldots,\gamma,\gamma^2)\qquad\text{and}\qquad B=E^{-1}CE.
\end{equation*}
For every $n\geq m$ we have
\begin{equation*}
 B^n\in\M_d(\V)\quad\Longleftrightarrow\quad (C^n)_{d,1}\in \gamma^2\V.
\end{equation*}
\end{lemma}

\begin{proof}
For $n\geq m$, we have $C^n=C^mC^{n-m}\in\gamma\M_d(\V)$.
Since $B^n=E^{-1}C^nE$, the $(d,1)$ entry of $B^n$
is $(C^n)_{d,1}/\gamma^2$. Every other entry is obtained
from the corresponding entry of $C^n$ by multiplication
by $1$, $\gamma^{\pm1}$, or $\gamma^2$, and hence
belongs to $\V$. Thus, $B^n\in\M_d(\V)$ if and only if
$(C^n)_{d,1}\in\gamma^2\V$.
\end{proof}

\subsection{A three-dimensional construction in the ramified case}\label{subsec:Tp-three}
In this subsection we prove the first case of Theorem~\ref{Theorem:Tp}: if $p$ ramifies in $\K$, then $\mdim_{\K} T_p=3$. This is the converse of Proposition~\ref{prop:Tp-necessary}. Since Lemma~\ref{lem:consecutive} yields $\mdim_{\K} T_p\geq3$, it suffices to construct a $3\times3$ representing matrix for $T_p$ over $\K$. Recall that $r=p+2$ and $m=6r$, and that $T_p$ has multiplicity $m$ and contains every integer at least $2m$.

\begin{prop}\label{prop:Tp-three}
If $p$ ramifies in $\K$, then $\mdim_{\K} T_p\leq3$.
\end{prop}

\begin{proof}
Since $p$ ramifies in $\K$, there is a nonzero prime ideal $\p$ of $\O_{\K}$ with $\nu_{\p}(p)\geq2$.
Let $\V=(\O_{\K})_{\p}$ and choose $\alpha\in\p\setminus\p^2$, so $\nu_{\p}(\alpha)=1$.
By \eqref{eq:Tp-def}, for every $k\geq0$ we have
\begin{equation*}
    m+3k+1\in T_p
    \quad\Longleftrightarrow\quad
    \nu_{\p}(k)+k\geq r,
\end{equation*}
in which $\nu_{\p}(0)=+\infty$. Indeed, both conditions hold for $k=0$ and for $k\geq r$.
For $1\leq k<r$, the inequality requires $\nu_{\p}(k)\geq1$ and hence $p\mid k$.
Since $r=p+2$, the only multiple of $p$ in this range is $k=p$, which satisfies the inequality since $\nu_{\p}(p)\geq2=r-p$.

To apply Lemma~\ref{lem:Tp-entry} with $\gamma=\alpha^{2r}$, we seek a matrix $C\in\M_3(\V)$ such that
$C^m\in\alpha^{2r}\M_3(\V)$ and the entries $g_n=(C^n)_{3,1}$ satisfy
\begin{equation}\label{eq:Tp-goal}
    g_n\in\alpha^{4r}\V
    \quad\Longleftrightarrow\quad n\in T_p
\end{equation}
for every $n\geq m$. Let
\begin{equation*}
    M=\megamatrix
        {\0}{\0}{\alpha}
        {1}{\0}{\alpha^{r+1}}
        {\0}{1}{\0},
    \qquad
    U=\megamatrix
        {1}{\0}{\0}
        {\0}{1}{\0}
        {\0}{-2r\alpha^r}{1},
    \qquad
    C=UMU^{-1}.
\end{equation*}
Since $U\in\GL_3(\V)$, we have $C\in\M_3(\V)$.
Moreover, $M$ is the companion matrix of
$x^3-\alpha^{r+1}x-\alpha$, which is therefore also
the characteristic polynomial of $C$.
The Cayley--Hamilton theorem yields
\begin{equation}\label{eq:Tp-cube}
    C^3=\alpha(I+\alpha^r C).
\end{equation}
Consequently,
\begin{equation*}
    C^m=(C^3)^{2r}
    =\alpha^{2r}(I+\alpha^r C)^{2r}
    \in\alpha^{2r}\M_3(\V).
\end{equation*}

It remains to establish \eqref{eq:Tp-goal}. Let $e_1,e_2,e_3$ denote the standard basis vectors
and recall that $g_i=(C^i)_{3,1}$ is the third entry of the vector $C^ie_1$. Since $U^{-1}e_1=e_1$
and $M^ie_1=e_{i+1}$ for $i=0,1,2$, we have
\begin{equation*}
    C^ie_1=UM^iU^{-1}e_1=Ue_{i+1}.
\end{equation*}
Thus, the entries in the third row of $U$ give
\begin{equation*}
    g_0=0,\qquad g_1=-2r\alpha^r,\qquad g_2=1.
\end{equation*}
Taking the $(3,1)$ entry in \eqref{eq:Tp-cube} yields
\begin{equation*}
    g_3=\alpha(g_0+\alpha^r g_1)
    =-2r\alpha^{2r+1}.
\end{equation*}

Every integer $n\geq m$ has the form $m+3k+s$, in which $k\geq0$ and $0\leq s\leq2$.
Since $m = 6r$, \eqref{eq:Tp-cube} and the binomial theorem ensure that
\begin{align*}
    C^{m+3k+s}
    &=(C^3)^{2r+k}C^s
    =\alpha^{2r+k}(I+\alpha^r C)^{2r+k}C^s\\
    &=\alpha^{2r+k} \sum_{j=0}^{2r+k} \binom{2r+k}{j}\alpha^{rj}C^{s+j} \\
    &\equiv\alpha^{2r+k}
        \bigl(C^s+(2r+k)\alpha^r C^{s+1}\bigr)
        \pmod{\alpha^{4r}\M_3(\V)}
\end{align*}
since $2r+k+rj\geq4r$ for $j\geq2$ and $C\in\M_3(\V)$.
Taking the $(3,1)$ entry, we obtain
\begin{equation*}
    g_{m+3k+s}
    \equiv\alpha^{2r+k}
        \bigl(g_s+(2r+k)\alpha^r g_{s+1}\bigr)
        \pmod{\alpha^{4r}\V}.
\end{equation*}
Substituting the values of $g_0,g_1,g_2,g_3$ yields
\begin{equation}\label{eq:Tp-target}
\begin{aligned}
    g_{m+3k}&\equiv0\pmod{\alpha^{4r}\V},\\
    g_{m+3k+1}&\equiv k\alpha^{3r+k}
        \pmod{\alpha^{4r}\V},\\
    g_{m+3k+2}&\equiv\alpha^{2r+k}
        \pmod{\alpha^{4r}\V}.
\end{aligned}
\end{equation}
Since $\nu_{\p}(\alpha)=1$, these congruences give
\begin{equation*}
\begin{aligned}
    &g_{m+3k}\in\alpha^{4r}\V,\\
    &g_{m+3k+1}\in\alpha^{4r}\V
        \quad\Longleftrightarrow\quad
        \nu_{\p}(k)+k\geq r,\\
    &g_{m+3k+2}\in\alpha^{4r}\V
        \quad\Longleftrightarrow\quad k\geq2r.
\end{aligned}
\end{equation*}
Thus, the definition of $T_p$ ensures that \eqref{eq:Tp-goal} holds.

Lemma~\ref{lem:Tp-entry} with $\gamma=\alpha^{2r}$ provides a matrix $B\in\M_3(\K)$ such that
\begin{equation*}
    B^n\in\M_3(\V)
    \quad\Longleftrightarrow\quad
    g_n\in\alpha^{4r}\V
    \quad\Longleftrightarrow\quad n\in T_p
\end{equation*}
for every $n\geq m$. Finally, Lemma~\ref{lem:Tp-crt} with $\P=\{\p\}$ yields $\mdim_{\K}T_p\leq3$.
\end{proof}

For $p=2$ and the quadratic fields in which $2$ ramifies, this construction leads to a simple explicit matrix, and Lemma~\ref{lem:Tp-crt} is not needed.

\begin{ex}\label{ex:T2-matrix}
Let $\K=\Q(\sqrt{D})$, in which $D$ is a squarefree integer with $D\equiv2$ or $3\pmod4$. Let $\alpha=\sqrt{D}$ if $D$ is even and $\alpha=1+\sqrt{D}$ if $D$ is odd. For example, $\alpha=\sqrt2$ for $\Q(\sqrt2)$ and $\alpha=1+i$ for $\Q(i)$. A computation confirms that
\begin{equation*}
 A=\begin{bmatrix}
 \0&\0&256\alpha\\
 \frac{1}{16}&\0&64\alpha\\[2pt]
 \0&\frac{1}{16}&\0
 \end{bmatrix}
\end{equation*}
satisfies $\S_{\K}(A)=T_2$; see \eqref{eq:T2}. By Lemma~\ref{lem:consecutive}, it suffices to compute $A^n$ for $1\leq n\leq50$, and the integrality of these powers depends only on $D$ modulo $256$.

The matrix $A$ is a simplification of the construction in Proposition~\ref{prop:Tp-three} with $p=2$ and $r=4$.
Here $2\O_{\K}=\p^2$ for some prime ideal $\p$. Since the norm of $\alpha$ is congruent to $2$ modulo $4$,
we have $\nu_{\p}(\alpha)=1$. Thus, we may replace $\alpha^4$ by $4$, since both have $\p$-adic valuation four.
Moreover, the matrix $U$ is unnecessary: omitting it replaces the factor $k$ in \eqref{eq:Tp-target} by $8+k$,
and $\nu_{\p}(8)=6$ ensures that $\nu_{\p}(8+k)+k\geq4$ if and only if $\nu_{\p}(k)+k\geq4$ for every $k\geq0$.
\end{ex}

\subsection{A four-dimensional construction over the rationals}\label{subsec:Tp-four}
Recall that $\mdim_{\K}T_p\geq3$ for every number field $\K$. If $p$ does not ramify in $\K$,
Proposition~\ref{prop:Tp-necessary} excludes equality, so $\mdim_{\K}T_p\geq4$.
Since $\mdim_{\K}T_p\leq\mdim_{\Q}T_p$, it remains only to construct a $4\times4$ rational representing matrix for $T_p$.
To do this, we apply Lemma~\ref{lem:Tp-entry} at two rational primes and combine the resulting matrices with Lemma~\ref{lem:Tp-crt}.
As before, $r=p+2$ and $m=6r$.

\begin{prop}\label{prop:Tp-four}
For every rational prime $p$, we have $\mdim_{\Q} T_p\leq4$.
\end{prop}

\begin{proof}
Let $\ell$ and $a$ be positive integers with $\ell\leq2m$ and $3\mid a$. For $n\geq m$, consider the condition
\begin{equation}\label{eq:Tp-cond}
    n\geq\ell\quad\text{or}\quad
    3\mid n\quad\text{or}\quad n\equiv m+1\pmod a.
\end{equation}
We claim that $n\in T_p$ if and only if \eqref{eq:Tp-cond} holds for both pairs
\begin{equation*}
    (\ell,a)=(2m,3)
    \qquad\text{and}\qquad
    (\ell,a)=(m+3r,3p).
\end{equation*}
Both conditions hold if $n\geq2m$ or $3\mid n$. For $m\leq n<2m$, the first condition excludes
precisely the integers congruent to $2$ modulo $3$. For $n=m+3k+1$, the second condition requires
$k\geq r$ or $p\mid k$. Since the only multiples of $p$ among $0,1,\ldots,r-1$ are $0$ and $p$, the claim follows from \eqref{eq:Tp-def}.

Dirichlet's theorem provides two distinct primes congruent to $1$ modulo $3p$, one for each pair $(\ell,a)$.
Fix one of the two pairs and its prime $q$, and let $\V$ be the localization of $\Z$ at $q\Z$.
Since $T_p$ has multiplicity $m$, Lemma~\ref{lem:Tp-crt} ensures that it suffices to construct, for each pair, a matrix $B\in\M_4(\Q)$ such that
\begin{equation*}
    B^n\in\M_4(\V)
    \quad\Longleftrightarrow\quad
    \text{\eqref{eq:Tp-cond} holds}
\end{equation*}
for every $n\geq m$.  We now construct such a matrix for any given $(\ell,a)$.

As in the proof of (e) $\Rightarrow$ (a) in Theorem~\ref{Theorem:DimensionTwo}, choose a primitive
root $g$ modulo every positive power of $q$. Since $a\mid(q-1)$, the integer
\begin{equation*}
b=g^{q^{2\ell-1}(q-1)/a}
\end{equation*}
has multiplicative order $a$, and $b^{a/3}$ has multiplicative order three, modulo both $q$ and $q^{2\ell}$.
Thus, \eqref{eq:Tp-cond} holds if and only if
\begin{equation*}
    q^{2\ell}\mid
    q^{2n}(b^{an/3}-1)(b^n-b^{m+1}).
\end{equation*}
Indeed, if \eqref{eq:Tp-cond} holds, then one of the three factors is divisible by $q^{2\ell}$.
Otherwise, $n<\ell$ and neither $b^{an/3}-1$ nor $b^n-b^{m+1}$ is divisible by $q$.

To apply Lemma~\ref{lem:Tp-entry} with $\gamma=q^\ell$, we seek a matrix $C\in\M_4(\Z)$ such that
\begin{align*}
    (C^n)_{4,1}
    &=q^{2n}(b^{an/3}-1)(b^n-b^{m+1})\\
    &=q^{2n}\bigl(b^{m+1}-b^{m+1+an/3}
        -b^n+b^{(1+a/3)n}\bigr)
\end{align*}
for every $n\geq0$. Let
\begin{equation*}
    C=q^2U\diag(1,b^{a/3},b,b^{1+a/3})U^{-1},
\end{equation*}
in which
\begin{equation*}
    U=\begin{bmatrix}
        1&\0&\0&\0\\
        -1&1&\0&\0\\
        -1&\0&1&\0\\
        b^{m+1}&-b^{m+1}&-1&1
    \end{bmatrix}
    \qquad\text{and}\qquad
    U^{-1}=\begin{bmatrix}
        1&\0&\0&\0\\
        1&1&\0&\0\\
        1&\0&1&\0\\
        1&b^{m+1}&1&1
    \end{bmatrix}.
\end{equation*}
The last row of $U$ and the first column of $U^{-1}$ show that $C$ has the desired property.
Moreover, since $U$ and $U^{-1}$ have integer entries,
\begin{equation*}
    C^m\in q^{2m}\M_4(\Z)
        \subseteq q^\ell\M_4(\V).
\end{equation*}
Thus, Lemma~\ref{lem:Tp-entry} yields the desired matrix $B$. Applying Lemma~\ref{lem:Tp-crt} to the two matrices so constructed completes the proof.
\end{proof}

\begin{ex}\label{ex:T2-rational}
Let $p=2$. Then $r=4$ and $m=24$, so the two pairs $(\ell,a)$
in the proof of Proposition~\ref{prop:Tp-four} are $(2m,3)=(48,3)$ and $(m+3r,3p)=(36,6)$.
Since $3p=6$ and ${7\equiv13\equiv1}\pmod{6}$, we may use the primes $7$ and $13$.
For each pair and its prime $q$, that proof yields the matrix $B=E^{-1}CE$, in which $C$ is as in that proof
and $E=\diag(1,q^\ell,q^\ell,q^{2\ell})$ is as in Lemma~\ref{lem:Tp-entry}.

For the first pair, let $q=7$ and choose the primitive root $g_1=3$. Then the integer
$b=g^{q^{2\ell-1}(q-1)/a}$ in the proof is $b_1=g_1^{2\cdot7^{95}}=3^{2\cdot7^{95}}$, and we obtain the matrix
\begin{equation*}
    B_7=7^2\begin{bmatrix}
        1&\0&\0&\0\\[2pt]
        (b_1-1)/7^{48}&b_1&\0&\0\\[2pt]
        (b_1-1)/7^{48}&\0&b_1&\0\\[2pt]
        (b_1-1)(b_1-b_1^{25})/7^{96}&b_1^{26}(b_1-1)/7^{48}&b_1(b_1-1)/7^{48}&b_1^2
    \end{bmatrix}.
\end{equation*}
For the second pair, let $q=13$ and choose the primitive root $g_2=2$. Now $b$ is $b_2=g_2^{2\cdot13^{71}}=2^{2\cdot13^{71}}$, and we obtain the matrix
\begin{equation*}
    B_{13}=13^2\begin{bmatrix}
        1&\0&\0&\0\\[2pt]
        (b_2^2-1)/13^{36}&b_2^2&\0&\0\\[2pt]
        (b_2-1)/13^{36}&\0&b_2&\0\\[2pt]
        (b_2^2-1)(b_2-b_2^{25})/13^{72}&b_2^{27}(b_2-1)/13^{36}&b_2(b_2^2-1)/13^{36}&b_2^3
    \end{bmatrix}.
\end{equation*}

As in the proof of Lemma~\ref{lem:Tp-crt}, we also need to exclude the exponents $1,2,\ldots,23$.
With the prime $2$ and $\rho=2$, that proof yields the matrix $B_2\in\M_4(\Q)$ whose first row is
$(\rho,\rho^{1-m},0,0)=(2,2^{-23},0,0)$ and whose other rows are zero. Let
\begin{equation*}
    h=2^{23}\cdot7^{94}\cdot13^{70},
    \qquad j=12h^{51},
\end{equation*}
and consider the matrix
\begin{equation*}
    A=91^jB_2+26^jB_7+14^jB_{13}.
\end{equation*}
The choice of $h$ ensures that $hB_q\in\M_4(\Z)$ for $q\in\{2,7,13\}$.
Since $j$ is divisible by $(q-1)q^{51\nu_q(h)}$ for each such $q$, Euler's theorem ensures that the
coefficient of $B_q$ in $A$ is congruent to $1$ modulo $q^{51\nu_q(h)}$, whereas the other two
coefficients are divisible by $q^{51\nu_q(h)}$. Consequently,
\begin{equation*}
    hA\equiv hB_q\pmod{q^{51\nu_q(h)}}.
\end{equation*}
Since $51=48+4-1=c+d-1$, the proof of Lemma~\ref{lem:Tp-crt} ensures that $\S_{\Q}(A)=T_2$.
\end{ex}

\begin{ex}\label{ex:T2-simple}
There are simpler representing matrices for $T_2$ over $\Q$. For example, let
\begin{equation*}
 A'=\begin{bmatrix}
 \0&\0&-2^{39}3^{11}&\0\\
 2^{-8}3^{-9}&\0&3^{18}&\0\\
 \0&\0&\0&2^{9}3^{9}\\
 \0&2^{-8}3^{-9}&2^{7}3^{-8}&\0
 \end{bmatrix}.
\end{equation*}
A computation of $(A')^n$ for $1\leq n\leq51$ and Lemma~\ref{lem:consecutive} confirm that $\S_{\Q}(A')=T_2$.
\end{ex}

We are now ready to prove Theorem~\ref{Theorem:Tp}.

\begin{proof}[Proof of Theorem~\ref{Theorem:Tp}]
The lower bound established after \eqref{eq:Tp-def},
Lemma~\ref{eq:DegBound}, and Proposition~\ref{prop:Tp-four}
yield $3\leq\mdim_{\K}T_p\leq\mdim_{\Q}T_p\leq4$.
Propositions~\ref{prop:Tp-necessary} and~\ref{prop:Tp-three}
show that $\mdim_{\K}T_p=3$ if and only if $p$ ramifies
in $\K$. Otherwise, $\mdim_{\K}T_p=4$.
\end{proof}

\begin{remark}\label{rem:Tp-index}
The proof of Theorem~\ref{Theorem:Tp} gives slightly more.
Let $b\geq2$ be an integer with $p\nmid(b-1)$, and let
$r=p+b$ and $m=6r$.
Let $T_{p,b}$ consist of $0$, all integers at least $2m$,
and the following integers in $[m,2m)$:
\begin{align*}
    T_{p,b}\cap[m,2m)
    &=\{n\in[m,2m):n\equiv0\pmod3\}\\
    &\qquad \cup\{n\in[m,3m/2):n\equiv m+1\pmod{3p}\}\\
    &\qquad \cup\{n\in[3m/2,2m):n\equiv1\pmod3\}.
\end{align*}
Then $T_{p,2}=T_p$ and, for every number field $\K$,
\begin{equation*}
    \mdim_{\K}T_{p,b}=
    \begin{cases}
        3&\text{if $\nu_{\p}(p)\geq b$ for some nonzero
            prime ideal $\p$ of $\O_{\K}$},\\
        4&\text{otherwise}.
    \end{cases}
\end{equation*}
Only two steps of the proof change.

First, since $p\nmid(b-1)$, we have $p\nmid(r-1)$
and hence $m+3(r-1)+1\notin T_{p,b}$.
In the proof of Proposition~\ref{prop:Tp-necessary},
we use this exponent and $k=r-1$ in place of
$m+3p+4$ and $k=p+1$, respectively.
This yields
\begin{equation*}
    puw^{p-1}y_2\in\V
    \qquad\text{and}\qquad
    uw^{r-2}y_2\notin\V
\end{equation*}
in place of \eqref{eq:Tp-valuation}, so
\begin{equation*}
    (b-1)\nu_{\p}(w)<\nu_{\p}(p).
\end{equation*}
Since $\nu_{\p}(w)>0$ as before, we have
$\nu_{\p}(p)\geq b$.

Second, suppose that $\nu_{\p}(p)\geq b$.
For $1\leq k<r$, if $p\nmid k$, then
$\nu_{\p}(k)=0$; if $p\mid k$, then
$\nu_{\p}(k)+k\geq b+p=r$.
Consequently,
\begin{equation*}
    m+3k+1\in T_{p,b}
    \quad\Longleftrightarrow\quad
    \nu_{\p}(k)+k\geq r
\end{equation*}
for every $k\geq0$, as needed in the proof of
Proposition~\ref{prop:Tp-three}.
The definition of $T_{p,b}$ again makes membership
for $n\geq m$ equivalent to \eqref{eq:Tp-cond} for both
pairs $(\ell,a)=(2m,3)$ and $(\ell,a)=(m+3r,3p)$,
so the construction in Proposition~\ref{prop:Tp-four}
applies without change.
\end{remark}

\begin{ex}
Since $2$ is the only prime that ramifies in $\Q(\sqrt{2})$ and in $\Q(\sqrt[4]{2})$, each
$T_p$ has the same matricial dimension over both fields. However, $2\O_{\K}$ is the square of a prime
ideal for $\K=\Q(\sqrt{2})$ and the fourth power of a prime ideal for $\K=\Q(\sqrt[4]{2})$.
Thus, $T_{2,4}$ has matricial dimension four over $\Q(\sqrt{2})$ and three over $\Q(\sqrt[4]{2})$.
\end{ex}

\section{Sparse matrices}\label{Section:Sparse}
We conclude this paper with a result that demonstrates the field independence of matricial dimension for suitable sparse matrices.  At least in some circumstances beyond the $2 \times 2$ setting treated by Theorem~\ref{Theorem:DimensionTwo}, matricial dimension displays a certain rigidity. Of course, the constructions in Section~\ref{sec:Tp} show that this is not generally the case.

\begin{thm}\label{Theorem:Sparse}
Let $\K$ be a number field, let $d \geq 1$, and suppose that $A \in \M_d(\K)$ has at most one nonzero entry in each column (or at most one nonzero entry in each row). Then there exists $B \in \M_d(\Q)$ that has the same zero entries as $A$ and satisfies $\S_{\Q}(B) = \S_{\K}(A)$. In particular, if $S = \S_{\K}(A)$ and $\mdim_{\K} S = d$, then $\mdim_{\K} S = \mdim_{\Q} S$.
\end{thm}

\begin{proof}
Since the transpose operation preserves exponent semigroups, we may assume that $A$ has at most one nonzero entry in each column.
Let $\P$ denote the finite set of nonzero prime ideals $\p$ of $\O_{\K}$ such that $\nu_{\p}(a)\neq0$ for some nonzero
entry $a$ of $A$. Assign to each $\p\in\P$ a distinct rational prime $q_{\p}$ and define $\varphi\colon\K\to\Q$ by
\begin{equation*}
    \varphi(x)=
    \begin{cases}
        \displaystyle\prod_{\p\in\P}q_{\p}^{\nu_{\p}(x)}
            &\text{if $x\neq0$},\\
        0   &\text{if $x=0$},
    \end{cases}
\end{equation*}
with an empty product equal to $1$. Apply $\varphi$ entrywise and obtain a matrix 
$B=\varphi(A)\in\M_d(\Q)$ with the same zero entries as $A$.
Since each column of $A$ has at most one nonzero entry, each entry of $A^n$ is $0$ or a product of nonzero entries
of $A$. The multiplicativity of $\varphi$ and induction ensure that $\varphi(A^n)=B^n$ for every $n\geq0$.
Moreover, each nonzero entry $x$ of $A^n$ satisfies $\nu_{\q}(x)=0$ for every nonzero prime ideal $\q\notin\P$.
Thus, $A^n\in\M_d(\O_{\K})$ if and only if $B^n\in\M_d(\Z)$, so $\S_{\K}(A)=\S_{\Q}(B)$.
Finally, if $S=\S_{\K}(A)$ and $\mdim_{\K}S=d$, then Lemma~\ref{eq:DegBound} yields
$\mdim_{\K}S\leq\mdim_{\Q}S\leq d=\mdim_{\K}S$.
\end{proof}

\begin{ex}
Let $S=\semigroup{7,9,11,12,13,15,17}$, which has $m(S)=7$, $F(S)=10$, and $\mdim_{\Q}S=3$ \cite[Section~5.1, p.~346]{NSRM4}.
Observe that
\begin{equation*}
    S=\{0,7,9,11,12,13,\ldots\}.
\end{equation*}
Since $\s(S)=\{7,9\}$ and $\gcd(7,9)=1$, the small-element obstruction \cite[Theorem~18]{NSRM3}
(see also \cite[Lemma~3.1]{NSRM4}) ensures that $\mdim_{\Q}S\geq3$.
Moreover, Theorem~\ref{Theorem:DimensionTwo}(d), applied with $n=F(S)=10$, ensures that
$\mdim_{\L}S\geq3$ for every number field $\L$.

Let $\alpha=\sqrt{2}$ and $\K=\Q(\alpha)$. We claim that
\begin{equation*}
    A=\megamatrix
        {\0}{\alpha^4}{\alpha^{-2}}
        {\alpha^{-3}}{\0}{\0}
        {\0}{\0}{\0}
\end{equation*}
satisfies $\S_{\K}(A)=S$.
Since $A^3=\alpha A$, we have
\begin{equation*}
    A^{2k}=\megamatrix
        {\alpha^k}{\0}{\0}
        {\0}{\alpha^k}{\alpha^{k-6}}
        {\0}{\0}{\0}
    \quad\text{and}\quad
    A^{2k+1}=\megamatrix
        {\0}{\alpha^{k+4}}{\alpha^{k-2}}
        {\alpha^{k-3}}{\0}{\0}
        {\0}{\0}{\0}
\end{equation*}
for $k\geq1$ and $k\geq0$, respectively.
Since $\alpha^j\in\O_{\K}$ if and only if $j\geq0$, we have 
\begin{align*}
A^{2k}\in\M_3(\O_{\K}) &\iff k\geq6,\\
A^{2k+1}\in\M_3(\O_{\K}) &\iff k\geq3.    
\end{align*}
Consequently, $\mdim_{\K}S=3$ since
\begin{equation*}
    \S_{\K}(A)
    =\{0\}\cup\{2k:k\geq6\}\cup\{2k+1:k\geq3\}
    =S.
\end{equation*}

Each column of $A$ has precisely one nonzero entry, so Theorem~\ref{Theorem:Sparse} applies.
In $\O_{\K}=\Z[\sqrt{2}]$, the ideal $\p=\alpha\O_{\K}$ is prime and $\p$ is the unique prime ideal
dividing $2\O_{\K}$. Since $\nu_{\p}(\alpha)=1$ and $\nu_{\q}(\alpha)=0$ for every other nonzero prime ideal $\q$, 
we have $\P=\{\p\}$ in the proof of Theorem~\ref{Theorem:Sparse}. The choice $q_{\p}=2$ yields the rational representing matrix
\begin{equation*}
    B=\varphi(A)=\megamatrix
        {\0}{16}{1/4}
        {1/8}{\0}{\0}
        {\0}{\0}{\0}.
\end{equation*}
In particular, $\S_{\Q}(B)=S$. Unlike the matrix obtained in
\cite[Section~5.1]{NSRM4} via the companion-matrix method, $B$ has only three nonzero entries.
Together with the earlier lower bound, the fact that
$B$ also represents $S$ over every number field $\L$
yields $\mdim_{\L}S=3$.
\end{ex}

\bibliography{main}
\bibliographystyle{amsplain}

\end{document}